\documentclass[11pt]{article}

\usepackage{latexsym,amssymb}
\usepackage{amsthm}
\usepackage{indentfirst}
\usepackage{amsmath}
\usepackage{mathrsfs}
\usepackage{xcolor}
\usepackage{fourier}
\usepackage[colorlinks=true,urlcolor=blue,backref=page]{hyperref}

\usepackage[a4paper,text={160true mm,230true mm},centering,top=35true mm,head=5true mm,headsep=2.5true mm,foot=8.5true mm]{geometry}

\newtheorem{theoremalph}{Theorem}

\newtheorem*{Main Theorem}{Main Theorem}

\newtheorem{Theorem}{Theorem}[section]
\newtheorem*{Theorem A}{Theorem A}
\newtheorem*{Theorem A'}{Theorem A'}
\newtheorem*{Theorem B'}{Theorem B'}

\newtheorem{Proposition}[Theorem]{Proposition}
\newtheorem{Lemma}[Theorem]{Lemma}

\newtheorem*{Claim}{Claim}
\newtheorem{Claim-numbered}[Theorem]{Claim}

\theoremstyle{definition}
\newtheorem{Definition}[Theorem]{Definition}

\newtheorem{Remark-numbered}[Theorem]{Remark}
\numberwithin{equation}{section}

 \def\NN{{\mathbb N}} 

 \def\RR{{\mathbb R}}

 \def\ZZ{{\mathbb Z}}

\def\cA{{\cal A}}  \def\cG{{\cal G}}  
\def\cB{{\cal B}}    
    
   \def\cP{{\cal P}} 
   \def\cQ{{\cal Q}}

\newcommand{\loc}{\operatorname{loc}}
\newcommand{\BBone}{{1\!\!1}}

\def\Id{\operatorname{Id}}

\def\dim{\operatorname{dim}}

\def\diam{\operatorname{diam}}

\def\ud{\operatorname{d}}

\def\Jac{\operatorname{Jac}}

\def\Leb{\operatorname{Leb}}

\newcommand{\R}{\mathbb R}

\newcommand{\dist}{\operatorname{dist}}
\newcommand{\Lip}{\operatorname{Lip}}
\newcommand{\Tail}{\operatorname{Tail}}
\newcommand{\sB}{\mathscr{B}}
\newcommand{\graph}{\operatorname{graph}}

\hypersetup{pdftitle={The Bernoulli Property of Sinai-Ruelle-Bowen Measures in Banach Spaces}}

\begin{document}

\title{The Bernoulli property of Sinai--Ruelle--Bowen measures in Banach spaces}
\author{Wenhui Ma, Chiyi Luo and Yun Zhao\textsuperscript{*}}
\date{}
\makeatletter
\renewcommand{\@maketitle}{%
  \vspace*{-5.5mm}%
  \centering
  {\linespread{1}\LARGE \@title\par}%
  \vspace{.7em}%
  {\large \@author\par}%
  \vspace{-.45em}%
}
\makeatother
\maketitle

\begingroup
\renewcommand{\thefootnote}{}
\makeatletter
\renewcommand{\@makefntext}[1]{\noindent#1}
\makeatother
\footnotetext[0]{%
  \noindent\makebox[5.5em][l]{\textit{MSC2020.}}Primary:~37D25.\quad Secondary:~37A25, 37A35, 37L40.\par
  \noindent\makebox[5.5em][l]{\textit{Keywords.}}SRB measures, Bernoulli property, K-property, infinite-dimensional dynamical systems.\par
  \nobreak\vskip .4\baselineskip
  \hrule width .4\columnwidth height .4pt
  \nobreak\vskip .4\baselineskip
  \noindent\hspace*{1.8em}This work was partially supported by National Key R\&D Program of China (2022YFA1005802).
  C.~Luo is partially supported by NSFC (12501244) and Early-Career Young Scientists and Technologists Project of Jiangxi Province (20252BEJ730033).
  Y.~Zhao is partially supported by NSFC (12271386).}
\endgroup

\begin{abstract}
We prove that every weakly mixing hyperbolic SRB measure of a $C^2$ injective map on a separable Banach space is Bernoulli, provided that it is supported on a compact invariant set on which the Kuratowski measure of noncompactness of the derivative cocycle has negative exponential growth rate.
\end{abstract}

\tableofcontents

\section{Introduction}\label{SEC:1}

In ergodic theory, the Bernoulli property is regarded as one of the strongest ergodic properties, as illustrated by the following hierarchy:
$$
\text{ergodicity}
\;\Longleftarrow\; \text{weak mixing}
\;\Longleftarrow\; \text{mixing}
\;\Longleftarrow\; \text{K-property}
\;\Longleftarrow\; \text{Bernoulli property}.
$$
An invertible measure-preserving system is called \emph{Bernoulli} if it is measure-theoretically isomorphic to a two-sided Bernoulli shift.
Establishing the Bernoulli property for deterministic smooth dynamical systems is of fundamental importance for several reasons.
First, Ornstein's celebrated isomorphism theorem~\cite{Orn70,Orn70b} states that two Bernoulli shifts are measure-theoretically isomorphic if and only if they have the same metric entropy.
Thus, Bernoulli systems are completely classified up to measure-theoretic isomorphism by a single numerical invariant: the metric entropy.
Second, the Bernoulli property is one of the strongest ergodic properties, implying the K-property, mixing of all orders, and countable Lebesgue spectrum.

The study of the Bernoulli property for smooth hyperbolic systems was initiated by Ornstein and Weiss~\cite{OrW73}, who introduced the criterion of very weak Bernoulli (VWB) partitions and established the Bernoulli property for hyperbolic toral automorphisms with respect to Lebesgue measure and for geodesic flows on closed surfaces of negative curvature with respect to Liouville measure.

For equilibrium states in uniformly hyperbolic systems, Bowen~\cite{Bow74} and Ratner~\cite{Rat74} subsequently established the Bernoulli property for Axiom~A diffeomorphisms and Anosov flows, respectively, under suitable mixing assumptions.
In the nonuniformly hyperbolic setting, Pesin~\cite{Pes77} proved that smooth volume-preserving diffeomorphisms with nonzero Lyapunov exponents are Bernoulli on each ergodic component up to a finite cyclic permutation. In particular, weak mixing implies the Bernoulli property.
Ledrappier~\cite{Led84} extended this result to dissipative systems, proving that every weakly mixing hyperbolic SRB measure of a $C^{1+\beta}$ diffeomorphism is Bernoulli.

For equilibrium states of H\"older continuous or geometric potentials on surfaces, Sarig~\cite{Sar11,Sar13} developed a symbolic coding using countable Markov partitions and proved that every ergodic hyperbolic equilibrium measure of positive entropy is measure-theoretically isomorphic to the product of a Bernoulli shift and a finite rotation. In particular, weak mixing implies the Bernoulli property.
This symbolic coding framework was subsequently extended by Ben Ovadia~\cite{BOv18} to nonuniformly hyperbolic diffeomorphisms of compact manifolds of arbitrary finite dimension.
Further developments include the work of Chernov and Haskell~\cite{CH96} on the Bernoulli property of nonuniformly hyperbolic K-systems with singularities, such as hyperbolic billiards.
More recently, Luo and Yang~\cite{LuoYang} established the Bernoulli property for weakly mixing hyperbolic SRB measures of general $C^{1+\beta}$ flows with singularities.

Many systems in physics and applied mathematics, such as those given by dissipative partial differential equations and delay differential equations, are naturally defined on infinite-dimensional Banach or Hilbert spaces.
Their time-one maps are often $C^2$ and injective, with compact or asymptotically compact derivatives.
The long-term dynamics often take place on compact invariant sets with only finitely many unstable directions.

Over the past few decades, many basic results of smooth ergodic theory have been extended to infinite-dimensional spaces.
The multiplicative ergodic theorem was developed in this setting by Ruelle~\cite{Ruelle1982}, Ma\~n\'e~\cite{Mane83}, Thieullen~\cite{Thie87}, and Lian and Lu~\cite{LL2010}.
Invariant manifolds and horseshoes were studied by Lian and Young~\cite{LY2011} and Lian and Ma~\cite{LM2020}.
Blumenthal and Young~\cite{BY1,BY2} developed the entropy theory of SRB measures and proved the absolute continuity of stable foliations in Banach spaces.
Related results for random dynamical systems were obtained by Luo and Zhao~\cite{LZ2024}.
For specific PDE models, Lu, Wang, and Young~\cite{LWY13} proved the existence of strange attractors supporting SRB measures for periodically forced parabolic equations.

Despite these developments, the K-property and the Bernoulli property for general nonuniformly hyperbolic SRB measures in Banach spaces remain largely open.
In particular, the results of Pesin and Ledrappier~\cite{Pes77,Led84}, which show that weak mixing implies the Bernoulli property, have not been extended to the Banach space setting of~\cite{BY1,BY2}.
Several difficulties arise in infinite dimensions: stable manifolds are infinite-dimensional, local stable stacks need not be compact, and $f$ need not be invertible on $\cB$.
Moreover, the Ledrappier--Strelcyn partitions subordinate to $W^s$ are no longer readily available.
We now state our main results.

Let $(\cB, |\cdot|)$ be a separable Banach space.
Consider $(f, \mu)$, where $f: \cB \to \cB$ is a map and $\mu$ is an $f$-invariant Borel probability measure.
We assume throughout that the following hypotheses hold:
\begin{enumerate}
	\item[(H1)] $f$ is $C^2$ Fr\'echet differentiable and injective, and the derivative $D_xf$ is injective for every $x \in \cB$.
	\item[(H2)] There is a compact set $\cA \subset \cB$ with $f(\cA) = \cA$ and $\mu(\cA) = 1$.
	\item[(H3)] For $\mu$-almost every $x$,
	$$\ell_\alpha(x) := \lim_{n \to \infty} \frac{1}{n} \log |D_xf^n|_\alpha \in [-\infty, 0),$$
	where $|\cdot|_\alpha$ denotes the Kuratowski measure of noncompactness (Definition~\ref{Def:alpha-norm}).
	\item[(H4)] $(f, \mu)$ has no zero Lyapunov exponent.
\end{enumerate}

\begin{Definition}\label{Def:alpha-norm}
The \emph{Kuratowski measure of noncompactness} of a bounded linear operator $T: \cB \to \cB$ is defined by
$$|T|_\alpha := \inf \bigl\{ r > 0 : T(B) \text{ can be covered by finitely many balls of radius } r \bigr\},$$
where $B := \{v \in \cB : |v| \le 1\}$ is the closed unit ball in $\cB$.
\end{Definition}

Note that by {\rm (H1)} and {\rm (H2)}, the restriction $f|_{\cA}: \cA \to \cA$ is a homeomorphism.
Denoting by $\sB(\cA)$ the Borel $\sigma$-algebra of $\cA$, we see that $(\cA, \sB(\cA), \mu, f)$ is an invertible measure-preserving system.

\begin{Definition}\label{Def:SRB}
An $f$-invariant Borel probability measure $\mu$ is called a \emph{Sinai--Ruelle--Bowen (SRB) measure} if it has at least one positive Lyapunov exponent $\mu$-almost everywhere and its conditional measures on unstable manifolds are absolutely continuous with respect to the induced volumes (see Section~\ref{SEC:Induced-volumes}).
\end{Definition}

We next recall the standard ergodic-theoretic notions of weak mixing, the K-property, K-mixing, and the Bernoulli property (see  \cite{CFS82,Wal82}).

\begin{Definition}\label{Def:weak-mixing}
An invariant probability measure $\mu$ is \emph{weakly mixing} if for any $A, B \in \sB(\cA)$,
$$
	\lim_{n \to \infty} \frac{1}{n} \sum_{i=0}^{n-1} \bigl|\mu(f^{-i}(A) \cap B) - \mu(A)\mu(B)\bigr| = 0.
$$
\end{Definition}

\begin{Definition}[Tail $\sigma$-algebra, K-property]\label{Def:K-property}
Let $(\cA, \sB(\cA), \mu, f)$ be an invertible measure-preserving system, and let $\cG \subset \sB(\cA)$ be a $\sigma$-subalgebra satisfying $f^{-1}\cG \subset \cG$.
The \emph{tail $\sigma$-algebra} of $\cG$ is
$$
	\Tail(\cG) := \bigcap_{n \ge 0} f^{-n}\cG.
$$
We say that $\mu$ has the \emph{K-property} if there exists a $\sigma$-subalgebra $\cG \subset \sB(\cA)$ with $f^{-1}\cG \subset \cG$ such that
\begin{itemize}
	\item $\Tail(\cG) = \{\varnothing, \cA\}$ modulo $\mu$;
	\item $\bigvee_{n=0}^{\infty} f^{n}\cG = \sB(\cA)$ modulo $\mu$.
\end{itemize}
\end{Definition}

\begin{Definition}[K-mixing]\label{Def:K-mixing}
An invariant probability measure $\mu$ is called \emph{K-mixing} if for every $A \in \sB(\cA)$ and every finite measurable partition $\cP$ of $\cA$,
$$
	\lim_{n \to \infty} \sup_{m\geq n} \Big\{\bigl|\mu(A \cap B) - \mu(A)\mu(B)\bigr|: B \in \bigvee_{k=n}^{m} f^{-k}\sigma(\cP) \Big\} = 0,
$$
where $\sigma(\cP)$ denotes the finite $\sigma$-algebra generated by $\cP$.
\end{Definition}
Recall that an invertible measure-preserving system has the K-property if and only if it is K-mixing; see~\cite[Chapter~10.8]{CFS82}.

\begin{Definition}\label{Def:Bernoulli}
An invertible measure-preserving system is called \emph{Bernoullian} if it is measure-theoretically isomorphic to a two-sided Bernoulli shift.
In the present setting we also say that $\mu$ is \emph{Bernoullian}.
\end{Definition}

Our main result is the following theorem.

\begin{theoremalph}\label{Thm:A}
Suppose \textup{(H1)--(H4)} hold.
If $\mu$ is a weakly mixing SRB measure, then $\mu$ is Bernoullian.
\end{theoremalph}

Following the classical strategy of Ornstein and Weiss~\cite{OrW73}, Theorem~\ref{Thm:A} reduces to the following two theorems.

\begin{Theorem}\label{Thm:weakly-to-K}
Suppose \textup{(H1)--(H4)} hold.
If $\mu$ is a weakly mixing SRB measure, then $\mu$ has the K-property.
\end{Theorem}

\begin{Theorem}\label{Thm:K-to-B}
Suppose \textup{(H1)--(H4)} hold.
If $\mu$ is an SRB measure with the K-property, then $\mu$ is Bernoullian.
\end{Theorem}

Unlike in the finite-dimensional setting, several difficulties arise in Banach spaces: stable manifolds may be infinite-dimensional, local stable stacks need not be compact, $f$ need not be invertible on $\cB$, and Ledrappier--Strelcyn partitions subordinate to $W^s$ are no longer available.
Our proof addresses these difficulties in three main steps:

Using the results of~\cite{BY1,BY2}, we first establish the $C^1$ continuity of local stable and unstable stacks in common coordinates (Lemma~\ref{Lem:stacks}).
Combining this with the uniform estimates in~\cite{BY2} and the continuity of determinants, we show that the Jacobians of stable holonomies between nearby unstable plaques are uniformly close to $1$ (Proposition~\ref{Prop:holonomy-small}).
We also obtain uniform estimates for the densities of SRB conditional measures and the volumes of unstable plaques (Theorem~\ref{Thm:SRB}).

To overcome the lack of measurable partitions subordinate to $W^s$, which prevents us from directly applying \cite[Theorem~B]{LY85}, we construct an increasing sequence of finite partitions $\{\cP_m\}_{m\geq1}$ induced by balls covering $\cA$, with the small boundary property (Lemma~\ref{Lem:partitions}).
These partitions allow us to construct a generating $\sigma$-algebra whose tail $\sigma$-algebra consists of $s$-saturated sets.
We thus reduce the proof of the K-property to that of $W^s$-metric transitivity (Theorem~\ref{thm:reduction}).
We then prove $W^s$-metric transitivity for weakly mixing SRB measures by combining Anosov's argument, weak mixing, and the absolute continuity of stable holonomies (Theorem~\ref{Thm:metrically-transitive}).

Finally, we show that every partition $\cP_m$ constructed in Lemma~\ref{Lem:partitions} is very weak Bernoulli for the measure-preserving system $(\cA,\sB(\cA),\mu,f^{-1})$ (Theorem~\ref{Thm:partition-VWB}).
Theorem~\ref{Thm:K-to-B} then follows from Ornstein's theorem, completing the proof of Theorem~\ref{Thm:A}.

The paper is organized as follows.
In Section~\ref{SEC:Prelim}, we recall some basic results of smooth ergodic theory in Banach spaces.
In Section~\ref{SEC:Stacks-Rectangles}, we establish the $C^1$ continuity of local stacks, obtain estimates for stable holonomy maps and SRB conditional measures, and construct pairwise disjoint rectangles covering Pesin sets.
In Section~\ref{SEC:K-property}, we construct partitions with the small boundary property and prove Theorem~\ref{Thm:weakly-to-K}.
Finally, in Section~\ref{SEC:B-property}, we establish the very weak Bernoulli property for the partitions and complete the proof of Theorem~\ref{Thm:K-to-B}.

\section{Preliminaries}\label{SEC:Prelim}

In this section, we recall some basic facts about the geometry of Banach spaces and several results from smooth ergodic theory in separable Banach spaces~\cite{BY1,BY2,LL2010,LM2020,LY2011,LZ2024}, mainly following the framework of \cite{BY1,LZ2024}.

\subsection{Induced volumes}\label{SEC:Induced-volumes}
We first recall the definitions of volume on finite-dimensional subspaces and submanifolds of a Banach space, following Blumenthal and Young~\cite[Section~3]{BY1}.
Let $(\cB, |\cdot|)$ be a separable Banach space.
For nontrivial closed linear subspaces $E, F \subset \cB$, define the Hausdorff distance between their unit spheres by
$$d_H(E, F) := \max \left\{ \sup_{u \in S_E} \dist(u, S_F),\, \sup_{v \in S_F} \dist(v, S_E) \right\},$$
where $S_E := \{v \in E : |v| = 1\}$ and $\dist(v, A) := \inf_{u \in A} |v - u|$.

For a finite-dimensional subspace $E \subset \cB$ with $\dim E = k$, the \emph{induced volume} $m_E$ is the unique Haar measure on $E$ satisfying $m_E(B_E) = \omega_k$, where $B_E := \{v \in E : |v| \le 1\}$ and $\omega_k$ is the Euclidean volume of the unit ball in $\RR^k$.
Given Banach spaces $(\cB_1, |\cdot|_1)$ and $(\cB_2, |\cdot|_2)$, a bounded linear operator $A: \cB_1 \to \cB_2$, and a $k$-dimensional subspace $E \subset \cB_1$, the \emph{determinant} of $A|_E$ is defined by
$$
	\det(A|_E) :=
	\begin{cases}
		\dfrac{m_{A(E)}(A(B_E))}{m_E(B_E)}, & \dim A(E) = \dim E, \\[8pt]
		0, & \text{otherwise}.
	\end{cases}
$$
It follows directly from the definition that, for any $k$-dimensional subspaces $E,F,G\subset\cB$ and linear maps $A:E\to F$ and $B:F\to G$, we have
$\det(BA|_E)=\det(B|_F)\det(A|_E)$.
The following property follows from~\cite[Proposition~3.15]{BY1} (see also~\cite[Section~2.4]{LZ2024}).

\begin{Proposition}\label{Prop:det}
Let $(\cB, |\cdot|)$ be a Banach space and $k \in \NN$.
The map $(A, E) \mapsto \det(A|_E)$ is continuous on the set of pairs $(A, E)$, where $A: \cB \to \cB$ is an injective bounded linear operator and $E \subset \cB$ is a $k$-dimensional subspace, equipped with the operator norm and the metric $d_H$, respectively.
\end{Proposition}

Let $W \subset \cB$ be a $C^1$ embedded $k$-dimensional submanifold parametrized by a $C^1$ embedding $\phi: U \to \cB$, where $U \subset \RR^k$ is open.
The \emph{induced volume} $\nu_W$ on $W$ is defined by
$$\nu_W(V) := \int_{\phi^{-1}(V)} \det(D_y\phi) \, \ud\Leb_{\RR^k}(y)$$
for every Borel set $V \subset W$, where $\det(D_y\phi)$ is defined with respect to the Euclidean norm on $\RR^k$ and the Banach norm $|\cdot|$ on $T_{\phi(y)}W$.
By the change of variables formula, this definition is independent of the choice of parametrization and extends naturally to injectively immersed finite-dimensional submanifolds.

\subsection{Oseledets splitting, Lyapunov norms, and Pesin sets}\label{SEC:Pesin-blocks}
We recall the multiplicative ergodic theorem and the definitions of Lyapunov norms and Pesin blocks for maps on separable Banach spaces; see \cite{BY1,LL2010,LZ2024}.
\begin{Theorem}\label{Thm:MET}
Let $(f,\mu)$ be ergodic and satisfy {\rm (H1)--(H3)}.
Then $\ell_\alpha(x)=\ell_\alpha<0$ is constant $\mu$-almost everywhere.
For every $\lambda_\alpha\in(\ell_\alpha,0)$, there exist a measurable $f$-invariant set $\Gamma\subset\cA$ of full $\mu$-measure, a nonnegative integer $r$, and constants $\lambda_1>\lambda_2>\cdots>\lambda_r>\lambda_\alpha$, together with a measurable splitting
$$
\cB=E_1(x)\oplus E_2(x)\oplus\cdots\oplus E_r(x)\oplus F(x),
\qquad x\in\Gamma,
$$
satisfying the following properties:
\begin{enumerate}
	\item[(1)] For each $1\leq i\leq r$, there is an integer $m_i\geq1$ such that $\dim E_i(x)=m_i$ and $D_xf(E_i(x))=E_i(fx)$ for every $x\in\Gamma$.
	Moreover, for every $x\in\Gamma$ and every $v\in E_i(x)\setminus\{0\}$,
	$$
	\lim_{n\to\infty}\frac{1}{n}\log|D_xf^nv|
	=\lambda_i
	=-\lim_{n\to\infty}\frac{1}{n}
	\log\bigl|(D_{f^{-n}x}f^n|_{E_i(f^{-n}x)})^{-1}v\bigr|.
	$$
	
	\item[(2)] For every $x\in\Gamma$, the subspace $F(x)$ is closed and has finite codimension, $D_xf(F(x))\subset F(fx)$, and
	$$
	\limsup_{n\to\infty}\frac{1}{n}
	\log|D_xf^n|_{F(x)}|\leq\lambda_\alpha.
	$$
	
	\item[(3)] For each $1\leq i\leq r$, let $\pi_i(x)$ denote the projection onto $E_i(x)$ associated with the above splitting.
	Then, for every $x\in\Gamma$,
	$$
	\lim_{n\to\pm\infty}\frac{1}{n}\log|\pi_i(f^nx)|=0.
	$$
\end{enumerate}
\end{Theorem}
Assume from now on that $(f, \mu)$ is ergodic and satisfies {\rm (H1)--(H4)}, and that $\mu$ has at least one positive Lyapunov exponent.
Fix $\lambda_\alpha \in (\ell_\alpha, 0)$.
By {\rm (H4)}, for every $x\in\Gamma$, we obtain a $Df$-invariant hyperbolic splitting $\cB=E^u(x)\oplus E^s(x)$ into closed subspaces, where
$$
E^u(x):=\bigoplus_{\lambda_i>0}E_i(x),
\quad
E^s(x):=F(x)\oplus\bigoplus_{\lambda_i<0}E_i(x).
$$
Then $d_u := \dim E^u(x) \ge 1$ is finite and independent of $x \in \Gamma$.
For convenience, for each $x\in\Gamma$ and integer $n\geq0$, we write $D_xf^{-n}|_{E^u(x)}:=(D_{f^{-n}x}f^n|_{E^u(f^{-n}x)})^{-1}$.
Denote by $\pi_x^u$ and $\pi_x^s$ the associated projections onto $E^u(x)$ and $E^s(x)$, respectively, and set
$$
	\lambda_0 := \min\bigl\{|\lambda_\alpha|,\, |\lambda_1|, \dots, |\lambda_r|\bigr\} > 0.
$$
Fix $\chi \in (0, \lambda_0)$ and choose $0 < \varepsilon_0 < \chi/4$ sufficiently small. 
Following \cite[Section~5]{BY1}, for each $x\in\Gamma$, we define the \emph{Lyapunov norm} $\|\cdot\|'_x$ on $\cB=E^u(x)\oplus E^s(x)$ as follows:
\begin{align*}
	\|u\|'_x := \sum_{n=0}^{\infty} e^{n\chi} &|D_x f^{-n} u|,~~ u \in E^u(x), \quad \|v\|'_x := \sum_{n=0}^{\infty} e^{n\chi} |D_x f^n v|, ~~ v \in E^s(x), \\
	\|u + v\|'_x &:= \max\bigl\{\|u\|'_x,\, \|v\|'_x\bigr\}, ~~ u \in E^u(x),\ v \in E^s(x).
\end{align*}
Since $\chi \in (0, \lambda_0)$, these series converge for every $x \in \Gamma$ by Theorem~\ref{Thm:MET}.
We denote by $\|\cdot\|'$ and $\Lip'$ the operator norm and Lipschitz constant with respect to the Lyapunov norms, and for $r > 0$ we write
$$
	\widetilde B_x(r) := \{v \in \cB : \|v\|'_x \le r\},
	\qquad
	\widetilde B_x^\tau(r) := \{v \in E^{\tau}(x) : \|v\|'_x \le r\},\quad \tau \in \{u, s\}.
$$
For each $x\in\cB$, define $\exp_x(v):=x+v$ and the local lift $\widetilde f_x:=\exp_{f(x)}^{-1}\circ f\circ\exp_x$.
After replacing $\Gamma$ by an $f$-invariant Borel subset of full $\mu$-measure (still denoted by $\Gamma$), the Lyapunov norms and local lifts satisfy the following properties, with {\rm (1)} and {\rm (2)} following from \cite[Lemmas~5.1--5.2]{BY1}, respectively, and the common tempered function $\ell$ provided by \cite[Lemma~5.3]{BY1}.

\begin{Lemma}\label{Lem:Lyapunov-norm}
There exist a constant $r_0>0$ and a measurable function $\ell:\Gamma\to[1,+\infty)$ with $\ell(f^{\pm1}x)\leq e^{\varepsilon_0}\ell(x)$ such that, for every $x\in\Gamma$, the following properties hold:
\begin{enumerate}
	\item[(1)] For every $u\in E^u(x)$ and every $v\in E^s(x)$, $\|D_xf(u)\|'_{fx}\geq e^\chi\|u\|'_x$ and $\|D_xf(v)\|'_{fx}\leq e^{-\chi}\|v\|'_x$.
	Moreover, for every $w\in\cB$,
	$$
	\frac{1}{2}|w|\leq\|w\|'_x\leq\ell(x)|w|,
	\qquad
	\max\bigl\{|\pi_x^u|,|\pi_x^s|\bigr\}\leq\ell(x).
	$$
	
	\item[(2)] For every $0<\delta\leq r_0$, the restriction of $\widetilde f_x$ to $\widetilde B_x(\delta\ell(x)^{-1})$ satisfies
	$$
	\Lip'(\widetilde f_x-D_xf)\leq\delta,
	\quad
	\Lip'(D\widetilde f_x)\leq\ell(x).
	$$
\end{enumerate}
\end{Lemma}

Following \cite[Section~3.3]{LZ2024}, for each $\ell\geq1$, we define the \emph{Pesin set}
$$
\Lambda_\ell:=\{x\in\Gamma:\ell(x)\leq\ell\}.
$$
Clearly, the sets $\Lambda_\ell$ increase with $\ell$ and satisfy $\mu(\bigcup_{\ell\geq1}\Lambda_\ell)=\mu(\Gamma)=1$.
The continuity property of the Oseledets splitting on each $\Lambda_\ell$ follows from \cite[Proposition~3.2]{LZ2024}; see also \cite[Lemma~4.9]{BY1}.

\begin{Proposition}\label{Prop:continuity-splitting}
For every $\ell \ge 1$, the maps $x \mapsto E^u(x)$ and $x \mapsto E^s(x)$ are uniformly continuous on $\Lambda_\ell$ with respect to the Hausdorff distance $d_H$.
\end{Proposition}

\subsection{Local invariant manifolds and bounded distortion}\label{SEC:Local-manifolds}

For each $x \in \Gamma$, $\tau \in \{u, s\}$, and $r > 0$, denote by $B_x^\tau(r) := \{v \in E^\tau(x) : |v| \le r\}$ the closed ball in $E^\tau(x)$ with respect to the original Banach norm.
We recall the local invariant manifold theorem and its basic properties; see~\cite{BY1,BY2,LM2020,LY2011,LZ2024}.
\begin{Theorem}[Local unstable and stable manifolds]\label{Thm:local-manifolds}
	There exist constants $D_0>1$ and $\delta_1\in(0,r_0]$ such that, for every $0<\delta\leq\delta_1$ and every $x\in\Gamma$, there exist unique $C^{1,1}$ maps
	$$
	g_x^u:\widetilde B_x^u(\delta\ell(x)^{-1})\to\widetilde B_x^s(\delta\ell(x)^{-1}),
	\qquad
	g_x^s:\widetilde B_x^s(\delta\ell(x)^{-1})\to\widetilde B_x^u(\delta\ell(x)^{-1})
	$$
	with the following properties:
	\begin{enumerate}
		\item[(1)] For each $\tau\in\{u,s\}$, $g_x^\tau(0)=0$, $Dg_x^\tau(0)=0$, $\sup\|Dg_x^\tau\|'\leq1/10$ and $\Lip'(Dg_x^\tau)\leq D_0\ell(x)$.
		
		\item[(2)] Setting $W_\delta^\tau(x):=\exp_x(\graph g_x^\tau)$ for $\tau\in\{u,s\}$, we have
		$$
		f(W_\delta^u(x))\supset W_\delta^u(fx),
		\qquad
		f(W_\delta^s(x))\subset W_\delta^s(fx).
		$$
		
		\item[(3)] For every $y_1,z_1\in W_\delta^u(x)$, every $y_2,z_2\in W_\delta^s(x)$, and every integer $n\geq0$,
		$$
		\|f^{-n}y_1-f^{-n}z_1\|'_{f^{-n}x}
		\leq e^{-n\chi/2}\|y_1-z_1\|'_x,
		\qquad
		\|f^ny_2-f^nz_2\|'_{f^nx}
		\leq e^{-n\chi/2}\|y_2-z_2\|'_x.
		$$
		
		\item[(4)] The local unstable and stable manifolds are characterized by
		\begin{align*}
			W_\delta^u(x)
			&=\bigl\{y\in\cB:\|f^{-n}y-f^{-n}x\|'_{f^{-n}x}
			\leq\delta\ell(f^{-n}x)^{-1},~\forall n\geq0\bigr\},\\
			W_\delta^s(x)
			&=\bigl\{y\in\cB:\|f^ny-f^nx\|'_{f^nx}
			\leq\delta\ell(f^nx)^{-1},~\forall n\geq0\bigr\},
		\end{align*}
		where in the first equality we require $f^{-n}y$ to be well defined for every $n\geq0$.
	\end{enumerate}
\end{Theorem}

Fix $\delta=\delta_1$ and write $W_{\loc}^\tau(x):=W_{\delta_1}^\tau(x)$ for every $x\in\Gamma$ and $\tau\in\{u,s\}$.
The \emph{global unstable and stable manifolds} of $x$ are defined by
$$
W^u(x):=\bigcup_{n\geq0}f^n\bigl(W_{\loc}^u(f^{-n}x)\bigr),
\qquad
W^s(x):=\bigcup_{n\geq0}f^{-n}\bigl(W_{\loc}^s(f^nx)\bigr).
$$
Suppose that $x,y\in\Gamma$ and $y,z\in W_{\loc}^s(x)$.
By Theorem~\ref{Thm:local-manifolds}{\rm (3)} and Lemma~\ref{Lem:Lyapunov-norm}{\rm (1)}, for every $k\geq0$ we have
\begin{align*}
	\|f^kz-f^ky\|'_{f^ky}\leq\ell(f^ky)|f^kz-f^ky|\leq2\ell(f^ky)\|f^kz-f^ky\|'_{f^kx}\leq4\delta_1\ell(y)e^{(\varepsilon_0-\chi/2)k}.
\end{align*}
Since $\ell(f^ky)^{-1}\geq\ell(y)^{-1}e^{-k\varepsilon_0}$ and $2\varepsilon_0<\chi/2$, it follows that $\|f^kz-f^ky\|'_{f^ky}\leq\delta_1\ell(f^ky)^{-1}$ for all sufficiently large $k$.
Thus, by Theorem~\ref{Thm:local-manifolds}{\rm (4)}, we have $f^nz\in W_{\loc}^s(f^ny)$ for all sufficiently large $n$, and hence $z\in W^s(y)$.

We also recall the following bounded distortion estimate along local unstable manifolds; see \cite[Proposition~6.8]{BY1} and \cite[Section~4]{LZ2024}.

\begin{Lemma}\label{Lem:bounded-distortion}
	For every $\ell\geq1$, there exists a constant $D_\ell>0$ such that, for every $x\in\Lambda_\ell$, the limit
	$$
	\Delta(y,z):=\lim_{N\to\infty}\prod_{k=1}^{N}
	\frac{\det\bigl(D_{f^{-k}y}f|_{T_{f^{-k}y}W_{\loc}^u(f^{-k}x)}\bigr)}
	{\det\bigl(D_{f^{-k}z}f|_{T_{f^{-k}z}W_{\loc}^u(f^{-k}x)}\bigr)}
	$$
	exists uniformly for $y,z\in W_{\loc}^u(x)$ and satisfies $|\log\Delta(y,z)|\leq D_\ell|y-z|$.
\end{Lemma}

Finally, we recall the following property of global unstable manifolds for SRB measures; see \cite[Corollary~7.17]{BY1}.
\begin{Lemma}\label{Lem:Wu-in-A}
	If $\mu$ is an ergodic SRB measure satisfying {\rm (H1)--(H4)}, then $W^u(x)\subset\cA$ for $\mu$-almost every $x\in\Gamma$.
\end{Lemma}
Hence, whenever $\mu$ is an ergodic SRB measure, we may assume, after replacing $\Gamma$ by an $f$-invariant subset of full $\mu$-measure if necessary, that $W^u(x)\subset\cA$ for every $x\in\Gamma$.

\section{Absolute continuity of stable foliations and rectangles}\label{SEC:Stacks-Rectangles}

In this section, we establish the local geometric results needed for the proofs of Theorems~\ref{Thm:weakly-to-K} and~\ref{Thm:K-to-B}.
These include the $C^1$ continuity of local stacks in common coordinates, uniform distortion estimates for stable holonomy maps and comparisons of SRB conditional measures, and the construction of pairwise disjoint local product rectangles within given stacks.

\subsection{$C^1$-continuous local stacks in common coordinates}\label{SEC:Stacks}

Fix $\ell\geq1$ and $0<\delta\leq\delta_1$.
By Lemma~\ref{Lem:Lyapunov-norm}{\rm (1)}, we have $B_y^\tau(\delta/(2\ell^3))\subset\widetilde B_y^\tau(\delta\ell(y)^{-1})$ for every $y\in\Lambda_\ell$ and $\tau\in\{u,s\}$.
Then, the graph map $g_y^\tau$ defining the local manifold $W_\delta^\tau(y)$ is well defined on $B_y^\tau(\delta/(2\ell^3))$.

For each $x\in\cB$ and $r>0$, let $B(x,r):=\{y\in\cB:|x-y|\leq r\}$ denote the closed ball of radius $r$ centered at $x$.
The following lemma gives a representation of the local invariant manifolds of points in a Pesin set lying in a small ball as graphs in a common coordinate system, which allows us to study their continuous dependence on the base point.

Note that properties~{\rm (1)} and~{\rm (4)}, together with the $C^0$ continuity of $y\mapsto g_y^{w,\tau}$ on $B_w^\tau(\delta\ell^{-3}/4)$, are established in \cite[Section~6.2, Lemmas~6.5--6.7]{BY1} and \cite[Lemma~3.8]{BY2}.
We prove {\rm (2)} and~{\rm (3)} below.
\begin{Lemma}\label{Lem:stacks}
	For every $\ell\geq1$ and every $0<\delta\leq\delta_1$, there exists $r_1=r_1(\ell,\delta)>0$ such that, for every $w\in\Lambda_\ell$ and every $\tau,\tau'\in\{u,s\}$ with $\tau\neq\tau'$, the following properties hold:
	\begin{enumerate}
		\item[(1)] For every $y\in\Lambda_\ell\cap B(w,r_1)$, there exists a $C^{1,1}$ map $g_y^{w,\tau}:B_w^\tau(\delta\ell^{-3}/4)\to E^{\tau'}(w)$ such that
		$$
		\exp_y\bigl(\graph g_y^\tau|_{B_y^\tau(\delta\ell^{-3}/8)}\bigr)
		\subset\exp_w(\graph g_y^{w,\tau})
		\subset\exp_y\bigl(\graph g_y^\tau|_{B_y^\tau(\delta\ell^{-3}/2)}\bigr).
		$$
		
		\item[(2)] For every $y\in\Lambda_\ell\cap B(w,r_1)$, we have $\Lip\bigl((Dg_y^{w,\tau})|_{B_w^\tau(\delta\ell^{-3}/4)}\bigr)\leq 4D_0\ell^3$.
		
		\item[(3)] The map $y\mapsto g_y^{w,\tau}|_{B_w^\tau(\delta\ell^{-3}/8)}$ is continuous on $\Lambda_\ell\cap B(w,r_1)$ with respect to the $C^1$ norm.
		
		\item[(4)] For every $y_1,y_2\in\Lambda_\ell\cap B(w,r_1)$, either $\exp_w(\graph g_{y_1}^{w,\tau})=\exp_w(\graph g_{y_2}^{w,\tau})$ or they are disjoint.
	\end{enumerate}
\end{Lemma}
\begin{proof}
	From the construction in~\cite[Section~6.2]{BY1} and~\cite[Lemma~3.8]{BY2}, we have $g_y^{w, \tau} = \Phi_y^{\tau'} \circ (\Phi_y^\tau)^{-1}$, where $\Phi_y^{\sigma}(v) := \pi_w^{\sigma}(y - w + v + g_y^\tau(v))$ for $\sigma \in \{u, s\}$.
	By Theorem~\ref{Thm:local-manifolds}(1) and Lemma~\ref{Lem:Lyapunov-norm}(1), we have
	\begin{enumerate}
		\item[(a)] $|D_v g_y^\tau| \leq \ell/5$ for every $v\in B_y^\tau(\delta\ell^{-3}/2)$;
		\item[(b)] $\Lip(Dg_y^\tau) \leq 2D_0\ell^3$ on $B_y^\tau(\delta\ell^{-3}/2)$.
	\end{enumerate}
	By Proposition~\ref{Prop:continuity-splitting}, by taking $r_1$ sufficiently small, the map $\pi_w^\tau|_{E^\tau(y)}:E^\tau(y)\to E^\tau(w)$ is invertible, 
	\begin{enumerate}
		\item[(c)] $|{(\pi_w^\tau|_{E^\tau(y)})}^{-1}|\le 20/19$ and  $\max\big\{|\pi_w^\tau|_{E^{\tau'}(y)}|,~|\pi_w^{\tau'}|_{E^{\tau}(y)}|\big\}\leq 1/(20+4\ell)$ for all $y\in \Lambda_\ell\cap B(w,r_1)$.
	\end{enumerate}
    Moreover, by {\rm (1)}, we have $B_w^\tau(\delta\ell^{-3}/4)\subset\Phi_y^{\tau}(B_y^\tau(\delta\ell^{-3}/2))$.
	For $w_1,w_2\in B_y^\tau(\delta\ell^{-3}/2)$, since $\pi_w^\tau$ is linear, the preceding estimates imply
	\begin{align*}
		|\Phi^\tau_y(w_1)-\Phi^\tau_y(w_2)|
		&=|\pi_w^\tau(w_1-w_2)+\pi_w^\tau(g_y^\tau(w_1)-g_y^\tau(w_2))| \\
		&\ge |\pi_w^\tau(w_1-w_2)| -\bigl|\pi_w^\tau|_{E^{\tau'}(y)}\bigr| |g_y^\tau(w_1)-g_y^\tau(w_2)|\ge\frac{9}{10}|w_1-w_2|.
	\end{align*}
	Then, we conclude that 
	\begin{enumerate}
		\item[(d)] $|D_v{(\Phi^\tau_y)}^{-1}|\le 10/9$ for every $v\in B_w^\tau(\delta\ell^{-3}/4)$ and $\Lip({(\Phi^\tau_y)}^{-1})\le 10/9$ on $B_w^\tau(\delta\ell^{-3}/4)$.
		
	\end{enumerate}
	Moreover, by Item (b) and Item (c), we have 
	\begin{enumerate}
		\item[(e)] $\Lip(D\Phi^\tau_y)\leq D_0 \ell^{3}/(5+\ell)$ on $B_y^\tau(\delta \ell^{-3}/2)$;
		\item[(f)] $\Lip(D\Phi^{\tau'}_y)\leq D_0 \ell^3[(2\ell+11)/(5+\ell)]$ on $B_y^\tau(\delta \ell^{-3}/2)$;
		\item[(g)] $|D_v\Phi^{\tau'}_y|\leq (2\ell^2+11\ell+5)/(50+10\ell) $ for every $v\in B_y^\tau(\delta \ell^{-3}/2)$.
    \end{enumerate}	
	Using the formula $D_v(\Phi_y^\tau)^{-1}=(D_{(\Phi_y^\tau)^{-1}(v)}\Phi_y^\tau)^{-1}$ and the identity $A^{-1}-B^{-1}=A^{-1}(B-A)B^{-1}$, we obtain
	$$
	\Lip(D(\Phi_y^\tau)^{-1})\leq \left(\frac{10}{9}\right)^3 \cdot \dfrac{\ell^3}{\ell+5} \cdot D_0.
	$$
	Combining this estimate with {\rm (f)} and {\rm (g)} yields the uniform bound
	$$
	\Lip(Dg_y^{w,\tau})\leq4D_0\ell^3 \quad\text{on}~B_w^\tau(\delta\ell^{-3}/4).
	$$
	This proves Item (2).
	
    To prove {\rm (3)}, let $y_n\to y$ in $\Lambda_\ell\cap B(w,r_1)$ and set $G_n:=g_{y_n}^{w,\tau}-g_y^{w,\tau}$.
    By the $C^0$ continuity established in \cite[Lemma~6.5]{BY1} and \cite[Lemma~3.8]{BY2}, we have $\|G_n\|_{C^0}\to0$ on $B_w^\tau(\delta\ell^{-3}/4)$.
    Moreover, by {\rm (2)}, $\Lip(DG_n)\leq8D_0\ell^3$ on $B_w^\tau(\delta\ell^{-3}/4)$.
	For every $v\in B_w^\tau(\delta\ell^{-3}/8)$, every unit vector $h\in E^\tau(w)$, and every $0<t<\delta\ell^{-3}/8$, we have $v+sh\in B_w^\tau(\delta\ell^{-3}/4)$ for all $s\in[0,t]$.
	Hence, by the fundamental theorem of calculus
	$$
	|G_n(v+th)-G_n(v)-tD_vG_n(h)|
	=\left|\int_0^t\bigl(D_{v+sh}G_n-D_vG_n\bigr)(h)\,{\rm d}s\right|
	\leq4D_0\ell^3t^2.
	$$
	Dividing by $t$ and taking the supremum over all unit vectors $h\in E^\tau(w)$ and all $v\in B_w^\tau(\delta\ell^{-3}/8)$, we obtain
	$$
	\sup \big\{|D_vG_n|:v\in B_w^\tau(\delta\ell^{-3}/8)\big\}
	\leq\frac{2}{t}\cdot \|G_n\|_{C^0}+4D_0\ell^3t.
	$$
	Letting $n\to\infty$ and then $t\to0$ proves {\rm (3)}.
\end{proof}

\subsection{Absolute continuity of stable foliations}\label{SEC:Holonomy-SRB}

Fix $\ell\geq1$ and a sufficiently small $0<\delta\leq\min\{\delta_1/32,(640D_0\ell)^{-1}\}$, where $D_0>1$ and $\delta_1>0$ are the constants from Theorem~\ref{Thm:local-manifolds}.
Applying Lemma~\ref{Lem:stacks} with $32\delta\leq\delta_1$ in place of $\delta$, we obtain $r_1=r_1(\ell,\delta)>0$ and the $C^{1,1}$ graph maps $g_y^{w,\tau}:B_w^\tau(8\delta\ell^{-3})\to E^{\tau'}(w)$ (continuous in the $C^1$ norm on $B_w^\tau(4\delta\ell^{-3})$) for all $w\in\Lambda_\ell$ and $y\in\Lambda_\ell\cap B(w,r_1)$.
Let $w\in\Lambda_\ell$ and let $K_0$ be a compact subset of $\Lambda_\ell\cap B(w,r_1)$.
Define the \emph{local unstable and stable stacks} over $K_0$ by
\begin{align*}
	S^u(w,K_0,\delta)&:=\bigcup_{y\in K_0}\exp_w\bigl(\graph g_y^{w,u}|_{B_w^u(2\delta\ell^{-3})}\bigr),\\
	S^s(w,K_0,\delta)&:=\bigcup_{y\in K_0}\exp_w\bigl(\graph g_y^{w,s}|_{B_w^s(\delta\ell^{-3})}\bigr).
\end{align*}
Since $E^u(w)$ is finite-dimensional, $S^u(w,K_0,\delta)$ is compact as the image of $K_0\times B_w^u(2\delta\ell^{-3})$ under a continuous map (see \cite[Lemmas~6.5 and~6.7]{BY1} and~\cite[Lemmas~4.5 and~4.7]{LZ2024}).
In contrast, $S^s(w,K_0,\delta)$ need not be compact when $\cB$ is infinite-dimensional.
For convenience, for each $y\in K_0$, we write $\Sigma_y^s:=\exp_w(\graph g_y^{w,s}|_{B_w^s(\delta\ell^{-3})})$ and $\Sigma_y^u:=\exp_w(\graph g_y^{w,u}|_{B_w^u(2\delta\ell^{-3})})$.

To apply the absolute continuity results of \cite[Sections~4, 5]{BY2} at scale $\delta$, we verify below that, for any compact set $K\subset\Lambda_\ell$ and sufficiently small $\delta$ and $r_1=r_1(\ell,\delta)$, these larger graphs satisfy the transversality hypotheses of \cite[Section~4.1]{BY2} for every $y\in K\cap B(w,r_1)$:
\begin{enumerate}
	\item[(i)]   $g_y^{w,u}\bigl(B_w^u(2\delta\ell^{-3})\bigr)\subset B_w^s(\delta\ell^{-4}/2)$ and $\Lip\bigl(g_y^{w,u}|_{B_w^u(2\delta\ell^{-3})}\bigr)\leq (40\ell)^{-1}$;
	\item[(ii)] $g_y^{w,u}$ is $C^{1,1}$ on $B_w^u(2\delta\ell^{-3})$ with $\Lip(Dg_y^{w,u})\leq 4D_0 \ell^3$.
\end{enumerate}
Item~{\rm (ii)} follows directly from Lemma~\ref{Lem:stacks}{\rm (2)}.
To verify {\rm (i)}, recall that $0<\delta\leq\min\{\delta_1/32,(640D_0\ell)^{-1}\}$.
For every $w\in\Lambda_\ell$ and $y\in\Lambda_\ell\cap B(w,r_1)$, write $y-w=v_u+v_s$, where $v_u:=\pi_w^u(y-w)$ and $v_s:=\pi_w^s(y-w)$.
By construction, $g_y^{w,u}(v_u)=v_s$ and $|v_u|,|v_s|\leq\ell r_1$.
Moreover, since $T_y(\exp_w(\graph g_y^{w,u}))=E^u(y)$, we have
$$
D_{v_u}g_y^{w,u}
=\pi_w^s|_{E^u(y)}\circ\bigl(\pi_w^u|_{E^u(y)}\bigr)^{-1}.
$$
By the uniform continuity of the splitting on $\Lambda_\ell$ (Proposition~\ref{Prop:continuity-splitting}), we may reduce $r_1=r_1(\ell,\delta)>0$ so that for every $w\in\Lambda_\ell$ and every $y\in\Lambda_\ell\cap B(w,r_1)$, one has
$$
|D_{v_u}g_y^{w,u}|\leq\frac{1}{160\ell},
\quad
4D_0\ell^4r_1\leq\frac{1}{160\ell},
\quad
r_1\leq\frac{\delta}{8\ell^{5}}.
$$
Then, by Lemma~\ref{Lem:stacks}{\rm (2)} and the choice of $\delta$, for every $v\in B_w^u(2\delta\ell^{-3})$,
\begin{align*}
	|D_vg_y^{w,u}|
	\leq |D_{v_u}g_y^{w,u}|+4D_0\ell^3|v-v_u|\leq\frac{1}{160\ell}+8D_0\delta+4D_0\ell^4r_1 \leq\frac{1}{40\ell}.
\end{align*}
Finally, the mean value theorem gives
\begin{align*}
	|g_y^{w,u}(v)|
	\leq |v_s|+\frac{1}{40\ell}|v-v_u|\leq\ell r_1+\frac{1}{40\ell}\left(2\delta\ell^{-3}+\ell r_1\right) \leq 2\ell r_1+\frac{\delta}{20\ell^{4}}
	<\frac{\delta}{2\ell^{4}}.
\end{align*}
This proves {\rm (i)}.

Applying the same argument to $g_z^{w,s}$ and reducing $r_1=r_1(\ell,\delta)$ if necessary, we obtain
$$
g_z^{w,s}\bigl(B_w^s(\delta\ell^{-3})\bigr)
\subset B_w^u(\delta\ell^{-3}),
\qquad
\Lip\bigl(g_z^{w,s}|_{B_w^s(\delta\ell^{-3})}\bigr)
\leq\frac{1}{40\ell}\leq\frac{1}{10}
$$
for every $w\in\Lambda_\ell$ and every $z\in\Lambda_\ell\cap B(w,r_1)$.

Fix $w\in\Lambda_\ell$ and a compact set $K_0\subset\Lambda_\ell\cap B(w,r_1)$.
By {\rm (i)} and the preceding estimates on $g_z^{w,s}$, for every $y,z\in K_0$, the unstable plaque $\Sigma_y^u$ of $S^u(w,K_0,\delta)$ and the stable plaque $\Sigma_z^s$ of $S^s(w,K_0,\delta)$ intersect at a unique point.
Given any two unstable plaques $\Sigma_1,\Sigma_2$ of $S^u(w,K_0,\delta)$, set $\check\Sigma_i:=\Sigma_i\cap S^s(w,K_0,\delta)$ for $i=1,2$.
The \emph{stable holonomy map} $h^s:\check\Sigma_1\to\check\Sigma_2$ is defined by
 $$
 \{h^s(z)\}:=\Sigma_2\cap\Sigma_y^s,
 \quad \text{where}~~y\in K_0~~\text{satisfies}~~z\in\Sigma_1\cap\Sigma_y^s.
 $$
By Lemma~\ref{Lem:stacks}{\rm (4)}, this definition is independent of the choice of $y\in K_0$.
Moreover, $h^s$ is a homeomorphism by \cite[Lemma~3.9]{BY2}.

Recall the definition of Jacobians.
Let $(X,\sB_X,\mu_X)$ and $(Y,\sB_Y,\mu_Y)$ be measure spaces, and let $T:X\to Y$ be a measurable bijection.
A measurable function $\Jac(T):X\to[0,\infty)$ is called a \emph{Jacobian} of $T$ if
$$
\mu_Y(A)=\int_{T^{-1}(A)}\Jac(T)\,\ud\mu_X
$$
for every $A\in\sB_Y$.
For the stable holonomy map $h^s$ between unstable plaques $\Sigma_1$ and $\Sigma_2$, the Jacobians are always taken with respect to the induced volumes $\nu_{\Sigma_1}$ and $\nu_{\Sigma_2}$.
For convenience, for each integer $N\geq0$ and every $z\in\check\Sigma_1$, set
$$
J_N(z):=\frac{\det\bigl(D_zf^N|_{T_z\Sigma_1}\bigr)}
{\det\bigl(D_{h^s(z)}f^N|_{T_{h^s(z)}\Sigma_2}\bigr)}.
$$
By Proposition~\ref{Prop:continuity-splitting} and properties~{\rm (i)} and~{\rm (ii)}, the unstable plaques of $S^u(w,K_0,\delta)$ satisfy the transversality hypotheses of \cite[Section~4.1]{BY2} at scale $\delta$.
The following theorem follows from \cite[Theorems~A and~B]{BY2} and the estimates in the proof of \cite[Lemma~4.9]{BY2}, particularly those following \cite[equation~(14)]{BY2}.
\begin{Theorem}\label{Thm:holonomy}
	Fix $\ell\geq1$ and sufficiently small parameters $\delta$ and $r_1=r_1(\ell,\delta)$ as above.
	There exist constants $C_H\geq1$ and $A,\kappa>0$, depending only on $\ell$ and $\delta$, with the following properties.	
	For every $w\in\Lambda_\ell$, every compact set $K_0\subset\Lambda_\ell\cap B(w,r_1)$, and any two plaques $\Sigma_1,\Sigma_2$ of $S^u(w,K_0,\delta)$ with $\nu_{\Sigma_1}(\check\Sigma_1)>0$,
	\begin{itemize}
		\item the stable holonomy map $h^s:\check\Sigma_1\to\check\Sigma_2$ is absolutely continuous and satisfies $C_H^{-1}\leq\Jac(h^s)\leq C_H$.
		\item $J_N$ converges to $\Jac(h^s)$ uniformly on $\check\Sigma_1$ and satisfies
		\begin{equation}\label{eq:holonomy-tail}
			\left|\log\Jac(h^s)(z)-\log J_N(z)\right|
			\leq Ae^{-\kappa N}
		\end{equation}
		for every $N\geq0$ and every $z\in\check\Sigma_1$.
	\end{itemize}
\end{Theorem}
Combining Theorem~\ref{Thm:holonomy} with the $C^1$ continuity of local unstable stacks (Lemma~\ref{Lem:stacks}{\rm (3)}) and the continuity of determinants (Proposition~\ref{Prop:det}), we obtain the following uniform small-distortion estimate.

\begin{Proposition}\label{Prop:holonomy-small}
	Fix $\ell\geq1$, a compact set $K\subset\Lambda_\ell$, and sufficiently small parameters $\delta$ and $r_1=r_1(\ell,\delta)$ as above.
	For every $\eta>0$, there exists $\alpha=\alpha(K,\delta,\eta)\in(0,r_1)$ such that, for every $w\in K$, every compact set $K_0\subset K\cap B(w,\alpha)$, and any two plaques $\Sigma_1,\Sigma_2$ of $S^u(w,K_0,\delta)$ with $\nu_{\Sigma_1}(\check\Sigma_1)>0$, we have
	$$
	\Jac(h^s)(z)\in(1-\eta,1+\eta)
	$$
	for every $z\in\check\Sigma_1\cap B(w,\alpha)$ with $h^s(z)\in B(w,\alpha)$.
\end{Proposition}
\begin{proof}
	Fix $\eta>0$ and set $b_\eta:=\log(1+\eta)/2$.
	Choose $N\in\NN$ sufficiently large that $Ae^{-\kappa N}<b_\eta/2$, where $A$ and $\kappa$ are given by Theorem~\ref{Thm:holonomy}.
	By inequality \eqref{eq:holonomy-tail}, it suffices to show that $|\log J_N(z)|<b_\eta/2$ for every $z$ as in the proposition when $\alpha$ is sufficiently small.
	
	Fix $x\in K$ and set $K_x:=K\cap B(x,r_1/2)$ and $S_x^u:=S^u(x,K_x,\delta)$.
	By Lemma~\ref{Lem:stacks}{\rm (4)}, each $p\in S_x^u$ lies in a unique unstable plaque of $S_x^u$, denoted by $\Sigma_x(p)$.
	Define
	$$
	F_{N,x}(p):=\log\det\bigl(D_pf^N|_{T_p\Sigma_x(p)}\bigr),
	\qquad p\in S_x^u.
	$$
	To establish the continuity of $F_{N,x}$, consider the parametrization
	$$
	q_x:K_x\times B_x^u(2\delta\ell^{-3})\longrightarrow S_x^u,
	\qquad q_x(y,v):=x+v+g_y^{x,u}(v).
	$$
	For $p=q_x(y,v)$, we have $T_p\Sigma_x(p)=\graph(D_vg_y^{x,u})$.
	By {\rm (H1)}, Lemma~\ref{Lem:stacks}{\rm (3)}, and Proposition~\ref{Prop:det}, the map $F_{N,x}\circ q_x$ is continuous.
	Since $q_x$ is a continuous surjection from a compact space onto $S_x^u$, it follows that $F_{N,x}$ is continuous and hence uniformly continuous on $S_x^u$.
	
	Fix $0<r<\min\{r_1/4,\delta\ell^{-4}\}$.
	By compactness, we can cover $K$ by finitely many balls $B(x_j,r)$ with $x_j\in K$, $1\leq j\leq m$.
	By the uniform continuity of the finitely many maps $F_{N,x_j}$, we can choose $0<\alpha<r$ such that, for every $1\leq j\leq m$,
	$$
	|F_{N,x_j}(p)-F_{N,x_j}(p')|<b_\eta/2
	\quad\text{whenever }p,p'\in S_{x_j}^u\text{ and }|p-p'|\leq 2\alpha.
	$$
	
	Let $w,K_0,\Sigma_1,\Sigma_2$ be as in the proposition, and write $\Sigma_i=\Sigma_{y_i}^u$ with $y_i\in K_0$ for $i=1,2$.
	Fix $z\in\check\Sigma_1\cap B(w,\alpha)$ with $h^s(z)\in B(w,\alpha)$, and set $z_1:=z$ and $z_2:=h^s(z)$.
	Choose $x=x_j$ such that $w\in B(x,r)$.
	Then $K_0\subset K\cap B(x,2r)\subset K_x$.
	By Lemma~\ref{Lem:Lyapunov-norm}{\rm (1)}, for each $i=1,2$ we have
	$$
	|\pi_{y_i}^u(z_i-y_i)|\leq 2\ell\alpha<4\delta\ell^{-3},
	\qquad
	|\pi_x^u(z_i-x)|\leq 2\ell r<2\delta\ell^{-3}.
	$$
	Applying the second inclusion in Lemma~\ref{Lem:stacks}{\rm (1)} at $w$ and the first inclusion at $x$, both with $32\delta$, we obtain $z_i\in S_x^u$.
	Moreover, $\Sigma_i$ and $\Sigma_x(z_i)$ agree locally near $z_i$, and hence
	$$
	T_{z_i}\Sigma_i=T_{z_i}\Sigma_x(z_i).
	$$
	Since $|z-h^s(z)|\leq 2\alpha$, the definition of $J_N$ and the choice of $\alpha$ yield
	$$
	|\log J_N(z)|
	=|F_{N,x}(z)-F_{N,x}(h^s(z))|
	<b_\eta/2.
	$$
	Combining this with inequality \eqref{eq:holonomy-tail}, we obtain $|\log\Jac(h^s)(z)|<b_\eta$.
	Since $1-\eta<e^{-b_\eta}<e^{b_\eta}<1+\eta$, the proof is complete.
\end{proof}

\subsection{SRB conditional measures}\label{SEC:Rectangles}

Fix $\ell\geq1$ and sufficiently small parameters $\delta$ and $r_1=r_1(\ell,\delta)$ as in Section~\ref{SEC:Holonomy-SRB}.
Consider a local unstable stack $S:=S^u(w,K_0,\delta)$ with $\mu(S)>0$.
By Lemma~\ref{Lem:stacks}, the plaques of $S$ form a measurable partition $\xi$ of $S$, with $\xi(z)$ denoting the unique plaque containing $z$.

Let $\mu|_S:=\mu(S\cap\cdot)$ denote the restriction of $\mu$ to $S$, and write $\mu|_S=\int_S\mu_{\xi(x)}\,\ud\mu(x)$ for its Rokhlin disintegration with respect to $\xi$.
Recall that each plaque $\xi(x)$ is contained in $W^u_{\loc}(z)$ for some $z\in\Lambda_\ell$.
Thus, by Lemma~\ref{Lem:bounded-distortion}, the distortion function $\Delta(y,z)$ is well defined for every pair $y,z\in\xi(x)$.
For each plaque $\xi(x)$, let $\nu_{\xi(x)}$ denote its induced volume and let
$$
\nu_x(E):=\frac{\nu_{\xi(x)}(E\cap\xi(x))}{\nu_{\xi(x)}(\xi(x))}
$$
be the corresponding normalized induced volume on $\xi(x)$.
If $\mu$ is an ergodic SRB measure, then $\mu_{\xi(x)}$ is absolutely continuous with respect to $\nu_x$ for $\mu$-almost every $x\in S$.
More precisely, by~\cite[Theorem~7.16]{BY1}, the density function of $\mu_{\xi(x)}$ with respect to $\nu_{\xi(x)}$ is given by
\begin{equation}\label{eq:density}
	\frac{\ud \mu_{\xi(x)}}{\ud \nu_{\xi(x)}}(y) = \frac{\Delta(x, y)}{\int_{\xi(x)} \Delta(x, z) \, \ud\nu_{\xi(x)}(z)},~~y \in \xi(x) ~\Longrightarrow~\frac{\ud \mu_{\xi(x)}}{\ud \nu_{x}}(y) = \frac{\Delta(x, y)}{\int_{\xi(x)} \Delta(x, z) \, \ud\nu_{x}(z)}, ~~ y \in \xi(x) .
\end{equation}
Combining this with the bounded distortion estimate in Lemma~\ref{Lem:bounded-distortion}, we obtain the following theorem.

\begin{Theorem}\label{Thm:SRB}
Let $\mu$ be an ergodic SRB measure satisfying {\rm (H1)--(H4)}.
For every $\varepsilon>0$, there exists $\delta_0=\delta_0(\varepsilon,\ell)>0$ such that, for every $0<\delta\leq\delta_0$ and every local unstable stack $S=S^u(w,K_0,\delta)$ with $\mu(S)>0$, the following properties hold:
\begin{enumerate}
	\item[(1)] $1-\varepsilon \le [\ud \mu_{\xi(x)}/\ud \nu_x](y)\le 1 + \varepsilon$ for $\mu$-almost every $x \in S$ and every $y \in \xi(x)$,
	\item[(2)] $\nu_{\xi(x)}(\xi(x))/\nu_{\xi(y)}(\xi(y)) \leq (41/39)^{d_u}$ for all $x, y \in S$.
\end{enumerate}
\end{Theorem}
\begin{proof}
	By property~{\rm (i)} in Section~\ref{SEC:Holonomy-SRB}, we have $\diam(\xi(x))\leq 8\delta\ell^{-3}$.
	It follows from Lemma~\ref{Lem:bounded-distortion} that $|\log\Delta(x,y)|\leq 8D_\ell\delta\ell^{-3}$ for every $y\in\xi(x)$.
	This gives Theorem~\ref{Thm:SRB}{\rm (1)} by taking $\delta$ sufficiently small.
	
	To prove Theorem~\ref{Thm:SRB}{\rm (2)}, fix $x\in S$ and write $\xi(x)=\Sigma_{y_0}^u$ for some $y_0\in K_0$.
	The plaque $\Sigma_{y_0}^u$ is parametrized by $\psi_{y_0}(u):=w+u+g_{y_0}^{w,u}(u)$ for $u\in B_w^u(2\delta\ell^{-3})$.
	Since $D_u\psi_{y_0}=\Id+D_ug_{y_0}^{w,u}$, it follows from the definition of induced volume in Section~\ref{SEC:Induced-volumes} that
	$$
	\nu_{\xi(x)}(\xi(x))
	=\int_{B_w^u(2\delta\ell^{-3})}
	\det(D_u\psi_{y_0})\,\ud m_{E^u(w)}(u).
	$$
	Fix $u\in B_w^u(2\delta\ell^{-3})$.
	By property~{\rm (i)} in Section~\ref{SEC:Holonomy-SRB}, we have $|D_ug_{y_0}^{w,u}|\leq\ell^{-1}/40\leq1/40$.
	Hence,
	$$
	\frac{39}{40}|v|\leq|D_u\psi_{y_0}(v)|\leq\frac{41}{40}|v|,
	\qquad \forall v\in E^u(w).
	$$
	By the definition of the determinant, it follows that
	$$
	\left(\frac{39}{40}\right)^{d_u}
	\leq\det(D_u\psi_{y_0})
	\leq\left(\frac{41}{40}\right)^{d_u}.
	$$
	Integrating over $B_w^u(2\delta\ell^{-3})$, we obtain
	$$
	\left(\frac{39}{40}\right)^{d_u}m_{E^u(w)}\bigl(B_w^u(2\delta\ell^{-3})\bigr)
	\leq\nu_{\xi(x)}(\xi(x))
	\leq\left(\frac{41}{40}\right)^{d_u}m_{E^u(w)}\bigl(B_w^u(2\delta\ell^{-3})\bigr)
	$$
	for every $x\in S$.
	This proves Theorem~\ref{Thm:SRB}{\rm (2)}.
\end{proof}

\subsection{Rectangles covering Pesin sets}
Fix $\ell\geq1$ and sufficiently small parameters $\delta$ and $r_1=r_1(\ell,\delta)$ as in Section~\ref{SEC:Holonomy-SRB}.
Let $w\in\Lambda_\ell$ and let $K_0\subset\Lambda_\ell\cap B(w,r_1)$ be compact.
Set $S^u:=S^u(w,K_0,\delta)$ and $S^s:=S^s(w,K_0,\delta)$.
For each $\tau\in\{u,s\}$ and $z\in S^\tau$, denote by $\Sigma_z^\tau$ the unique plaque of $S^\tau$ containing $z$.
\begin{Definition}\label{Def:rectangle}
For $0<\alpha<r_1/4$, a measurable set $\Pi\subset\cA$ is called an \emph{$\alpha$-rectangle} with parent stacks $(S^u,S^s)$ if the following properties hold:
\begin{enumerate}
	\item[(1)] $\Pi\subset S^u\cap S^s\cap B(w,\alpha)$;
	\item[(2)] For every $y,z\in\Pi$, the unique intersection point $[y,z]$ of $\Sigma_y^u$ and $\Sigma_z^s$ belongs to $\Pi$.
\end{enumerate}
When $\alpha$ is fixed, we simply call $\Pi$ a \emph{rectangle}.
\end{Definition}

Note that, for any $\alpha$-rectangle $\Pi$ with parent stacks $(S^u,S^s)$ and every $z\in\Pi$, there exist $x_0,y_0\in K_0\subset\Lambda_\ell$ such that $\Sigma_z^u\subset W_{\loc}^u(x_0)$ and $\Sigma_z^s\subset W_{\loc}^s(y_0)$.

\begin{Proposition}\label{Pro:rectangle-covering}
Assume that $\mu$ is an ergodic SRB measure satisfying {\rm (H1)--(H4)}.
Fix $\ell\geq1$, a compact set $K\subset\Lambda_\ell\cap\Gamma$, and sufficiently small parameters $\delta$ and $r_1=r_1(\ell,\delta)$ as in Section~\ref{SEC:Holonomy-SRB}.
For every $0<\alpha<r_1/4$, there exists a finite family of pairwise disjoint $\alpha$-rectangles $\{\Pi_i\}_{i=1}^{N_*}$ such that
$$
K\subset\bigcup_{i=1}^{N_*}\Pi_i\subset\cA.
$$
Moreover, each $\Pi_i$ has parent stacks $S_i^u=S^u(w_i,K_i,\delta)$ and $S_i^s=S^s(w_i,K_i,\delta)$, where $w_i\in K$ and $K_i$ is a compact subset of $K\cap B(w_i,\alpha)$.
\end{Proposition}

\begin{proof}
	For every $0<\alpha<r_1/4$, we first show that there exist finitely many $\alpha$-rectangles $\{\Pi_i\}_{i=1}^{N}$ such that $K\subset\bigcup_{i=1}^{N}\Pi_i\subset\cA$.
	Set $\varepsilon_1:=\alpha/(2\ell)$.
	By compactness, there exist finitely many points $\{w_j\}_{j=1}^{N}\subset K$ such that $K=\bigcup_{j=1}^{N}K_j$, where $K_j:=K\cap B(w_j,\varepsilon_1/2)$.
	For each $1\leq j\leq N$ and $\tau\in\{u,s\}$, set $S_j^\tau:=S^\tau(w_j,K_j,\delta)$ and denote by $\Sigma_x^{j,\tau}$ the unique plaque of $S_j^\tau$ containing $x\in S_j^\tau$.
	For any $x,y\in K_j$, let $[x,y]$ denote the unique intersection point of $\Sigma_x^{j,u}$ and $\Sigma_y^{j,s}$, whose existence and uniqueness were established in Section~\ref{SEC:Holonomy-SRB}.
	Define
	$$
	\Pi_j:=\{[x,y]:x,y\in K_j\}.
	$$
	By construction, $\Pi_j\subset S_j^u\cap S_j^s\cap B(w_j,\alpha)$.
	Since $K_j\subset\Gamma$, we have $\Sigma_x^{j,u}\subset W_{\loc}^u(x)\subset\cA$ for every $x\in K_j$.
	Hence $\Pi_j\subset\cA$.
	
	By Lemma~\ref{Lem:stacks}{\rm (3)} and the uniform contraction of the graph maps, the map $(x,y)\mapsto[x,y]$ is continuous on $K_j\times K_j$.
	Thus $\Pi_j$ is compact.
	Moreover, since $[x,x]=x$ for every $x\in K_j$, we have $K_j\subset\Pi_j$.
	For any $p=[x_1,y_1]$ and $q=[x_2,y_2]$ in $\Pi_j$, Lemma~\ref{Lem:stacks}{\rm (4)} gives $[p,q]=[x_1,y_2]\in\Pi_j$.
	Therefore, each $\Pi_j$ is an $\alpha$-rectangle with parent stacks $(S_j^u,S_j^s)$, and $K\subset\bigcup_{j=1}^{N}\Pi_j\subset\cA$.
	
	To make these rectangles pairwise disjoint, we establish the following claim; see also \cite[Lemma~8.2]{Pes77} and \cite[Proposition~2.5]{LuoYang}.
	\begin{Claim}
		Let $\Pi$ and $\widetilde{\Pi}$ be two Borel $\alpha$-rectangles with parent stacks $S^\tau=S^\tau(w,K_0,\delta)$ and $\widetilde{S}^\tau=S^\tau(\widetilde{w},\widetilde{K}_0,\delta)$, respectively, for $\tau\in\{u,s\}$, where $K_0\subset\Lambda_\ell\cap B(w,\alpha)$ and $\widetilde{K}_0\subset\Lambda_\ell\cap B(\widetilde{w},\alpha)$.
		If $\Pi\cap\widetilde{\Pi}\neq\varnothing$, then $\Pi\cup\widetilde{\Pi}$ can be decomposed into at most five pairwise disjoint Borel $\alpha$-rectangles $\Pi(1),\dots,\Pi(5)$, each contained in either $\Pi$ or $\widetilde{\Pi}$ and inheriting its parent stacks.
	\end{Claim}
	
	\begin{proof}[Proof of the Claim]	
		Denote the plaques of $S^\tau$ and $\widetilde{S}^\tau$ through $z$ by $\Sigma_z^\tau$ and $\widetilde{\Sigma}_z^\tau$, respectively.
		We define the five sets as follows:
		$$
		\Pi(1):=\Pi\cap\widetilde{\Pi},\qquad
		\Pi(2):=\Pi\setminus\bigcup_{x\in\Pi(1)}\Sigma_x^s,\qquad
		\Pi(3):=\widetilde{\Pi}\setminus\bigcup_{x\in\Pi(1)}\widetilde{\Sigma}_x^s,
		$$
		$$
		\Pi(4):=(\Pi\setminus\Pi(1))\cap\bigcup_{x\in\Pi(1)}\Sigma_x^s,\qquad
		\Pi(5):=(\widetilde{\Pi}\setminus\Pi(1))\cap
		\bigcup_{x\in\Pi(1)}\widetilde{\Sigma}_x^s.
		$$
		By construction, we have $\Pi\cup\widetilde{\Pi}=\Pi(1)\cup \cdots \cup \Pi(5)$ and $\Pi(i)\cap\Pi(j)=\varnothing$ for all $i\neq j$.
		We now show that each nonempty $\Pi(i)$ is an $\alpha$-rectangle with its inherited parent stacks.
		
		\begin{list}{}{\settowidth{\labelwidth}{$\Pi(1)$:}\setlength{\leftmargin}{\labelwidth}\addtolength{\leftmargin}{\labelsep}}
			\item[$\Pi(1)$:] Fix $y,z\in\Pi(1)=\Pi\cap\widetilde{\Pi}$ and set $p:=[y,z]\in\Pi$.
			Since $y\in B(w,\alpha)\cap B(\widetilde{w},\alpha)$ and $K_0\subset B(w,\alpha)$, we have $|w-\widetilde{w}|\leq2\alpha$ and $K_0\subset B(\widetilde{w},3\alpha)\subset B(\widetilde{w},r_1)$.
			Recall that $\alpha<r_1/4$ and $r_1\leq\delta\ell^{-5}/8$ (see Section~\ref{SEC:Holonomy-SRB}).
			Applying Lemma~\ref{Lem:stacks}{\rm (1)} and~{\rm (4)} with $32\delta$ at both $w$ and $\widetilde{w}$, we obtain
			$$
			\Sigma_y^u\cap B(w,\alpha)\subset\widetilde{\Sigma}_y^u,
			\qquad
			\Sigma_z^s\cap B(w,\alpha)\subset\widetilde{\Sigma}_z^s.
			$$
			Since $p\in\Pi\subset B(w,\alpha)$, it follows that $p\in\widetilde{\Sigma}_y^u\cap\widetilde{\Sigma}_z^s\subset\widetilde{\Pi}$.
			Hence $p\in\Pi(1)$.
			\item[$\Pi(2)$:] For any $y,z\in\Pi(2)$, let $p=[y,z]\in\Pi$.
			If $p\in\Sigma_x^s$ for some $x\in\Pi(1)$, then $\Sigma_z^s=\Sigma_p^s=\Sigma_x^s$, contradicting $z\in\Pi(2)$. 
			Hence $p\in\Pi(2)$, and it follows that $\Pi(2)$ is an $\alpha$-rectangle.
			\item[$\Pi(3)$:] This is similar to the case of $\Pi(2)$.
			\item[$\Pi(4)$:] For any $y,z\in\Pi(4)=(\Pi\setminus\Pi(1))\cap\bigcup_{x\in\Pi(1)}\Sigma_x^s$, let $p=[y,z]\in\Pi$.
			Since $z\in\Sigma_x^s$ for some $x\in\Pi(1)$, we have $p\in\Sigma_z^s=\Sigma_x^s$.
			Suppose that $p\in\Pi(1)$.
			Choose $x'\in\Pi(1)$ such that $y\in\Sigma_{x'}^s$.
			Since $\Sigma_p^u=\Sigma_y^u$, we obtain that $y=[p,x']\in\Pi(1)$.
			This contradicts $y\in\Pi(4)$.
			Hence $p\notin\Pi(1)$, so $p\in\Pi(4)$.
			Thus $\Pi(4)$ is an $\alpha$-rectangle.
			\item[$\Pi(5)$:] The proof is the same as for $\Pi(4)$, with $\widetilde{\Pi}$ in place of $\Pi$.
		\end{list}
		Finally, we show that each $\Pi(i)$ is Borel.
		Clearly, $\Pi(1)=\Pi\cap\widetilde{\Pi}$ is Borel.
		Fix $x_0\in\Pi(1)$.
		Since $\Pi(1)$ is a rectangle, a point $z\in\Pi$ belongs to $\bigcup_{x\in\Pi(1)}\Sigma_x^s$ if and only if $[x_0,z]\in\Pi(1)\cap\Sigma_{x_0}^u$.
		By Lemma~\ref{Lem:stacks}{\rm (3)}, the map $z\mapsto[x_0,z]$ is continuous on $\Pi$.
		Since $\Sigma_{x_0}^u$ is compact and $\Pi(1)$ is Borel, it follows that $\Pi\cap\bigcup_{x\in\Pi(1)}\Sigma_x^s$ is Borel, and hence so are $\Pi(2)$ and $\Pi(4)$.
		The same argument applied to $\widetilde{\Pi}$ shows that $\Pi(3)$ and $\Pi(5)$ are Borel.
	\end{proof}
		
	By applying the claim successively to the rectangles $\{\Pi_i\}_{i=1}^{N}$ constructed above, we obtain, after finitely many steps, a finite family of pairwise disjoint $\alpha$-rectangles satisfying the required properties.
	This completes the proof of the proposition.
\end{proof}

\section{Proof of Theorem~\ref{Thm:weakly-to-K}: the K-property}\label{SEC:K-property}
To establish the K-property, we follow the strategy of \cite{Anosov,LuoYang}: we first show that the K-property follows from $W^s$-metric transitivity and then establish $W^s$-metric transitivity.
We begin by introducing the notion of $W^s$-metric transitivity.
\begin{Definition}\label{def:saturation}
	A measurable set $D\subset\cA$ is called \emph{$s$-saturated} if there exists a subset $\Gamma_D\subset\cA$ with $\mu(\Gamma_D)=1$ such that, for $\mu$-almost every $x\in D$,
	$$
	W^s(x)\cap\Gamma_D\subset D.
	$$
	The ergodic measure $\mu$ is \emph{$W^s$-metrically transitive} if every $s$-saturated
	set has measure zero or one.
\end{Definition}
The main result of this section is as follows.
\begin{Theorem}\label{thm:reduction}
	If an ergodic measure $\mu$ satisfies (H1)--(H4) and is $W^s$-metrically transitive, then $\mu$ has the K-property.
\end{Theorem}

\begin{Theorem}\label{Thm:metrically-transitive}
	Suppose \textup{(H1)--(H4)} hold.
	If $\mu$ is a weakly mixing SRB measure, then $\mu$ is $W^s$-metrically transitive.
\end{Theorem}
Thus, Theorem~\ref{Thm:weakly-to-K} follows directly from Theorems~\ref{thm:reduction} and~\ref{Thm:metrically-transitive}.
We now turn to the proofs of Theorems~\ref{thm:reduction} and~\ref{Thm:metrically-transitive}.

\subsection{Partitions with small-boundary property}\label{sec:partitions}

In this section, we construct a $\sigma$-algebra satisfying  the tail condition in Definition \ref{Def:K-property}. 
We first need to choose an increasing sequence of finite partitions $\{\cP_m\}_{m\geq1}$ of $\cA$ 
that satisfy a ``small-boundary property''. 
More precisely, for some arbitrarily small $\lambda_0>0$, we require that
$$\sum_{n\geq1}\mu\bigl(B(\partial\mathcal P_m,e^{-\lambda_0 n})\cap \cA\bigr)<\infty$$
for every $m\geq1$.
Unlike in the finite-dimensional manifold setting, the partitions considered here only need to cover $\cA$. 
Since $\cA$ is merely a compact set and need not have a smooth boundary, it is difficult to construct partitions with piecewise smooth boundaries directly on $\cA$. 
We therefore construct the partitions in $\cB$, ensuring that the boundaries of their elements are contained in the boundaries of small balls.

Let $\{B(x_i,r_i)\}_{i=1}^{n}$ be a finite collection of balls covering $\cA$, and set
$$\cP=\Big\{\Big[ \bigcap_{i\in I} B(x_i,r_i)\Big] \cap \bigcap_{i\notin I} \Big[ \cB \setminus B(x_i,r_i)\Big]:~\varnothing \neq I\subset \{1,\cdots,n\} \Big\}.$$
Note that the boundary of $\cP$ is contained in the union of the boundaries of these balls.
For convenience, we say that $\cP$ is induced by the finite collection of balls $\{B(x_i,r_i)\}_{i=1}^{n}$ covering $\cA$, or simply that $\cP$ is induced by finitely many balls covering $\cA$.

\begin{Lemma}\label{Lem:partitions}
	For every probability measure $\mu$ supported on $\cA$, there exists a sequence of partitions $\{\cP_m\}_{m\geq1}$ such that each $\cP_m$ is induced by finitely many balls covering $\cA$, $\cP_m\leq\cP_{m+1}$ for every $m\geq1$, ${\rm diam}(\cP_m)\to 0 $ as $m\to \infty$ and for every rational number $\lambda_0>0$,
	$$\sum_{n\geq0}\mu\bigl(B(\partial\cP_m,e^{-\lambda_0 n})\cap\cA\bigr)<\infty,~~~\forall m\geq1.$$
\end{Lemma}
We shall use the following lemma, whose proof can be found in \cite[Proposition~3.2]{LS1983}.
\begin{Lemma}\label{Lem:good-radii}
	Let $r_0>0$ and let $\nu$ be a finite non-negative Borel measure
	on $\mathbb{R}$ concentrated on $[0,r_0]$. Let $0<a<1$.
	Then the Lebesgue measure of the set
	$$
	\mathcal{L}(a)
	=
	\left\{
	r\in[0,r_0]:
	\sum_{k=0}^{\infty}\nu\bigl([r-a^k,r+a^k]\bigr)<\infty
	\right\}
	$$
	is equal to $r_0$.
\end{Lemma}

\begin{proof}[Proof of Lemma \ref{Lem:partitions}]
	Since $\cA$ is compact, there exists $r_0>0$ such that $|x-y|\leq r_0$ for all $x,y\in\cA$.
	For each integer $m\geq1$, choose a finite set $\mathcal I_m\subset\cA$ such that $\cA \subset \bigcup_{x\in \mathcal{I}_m}B(x,r_0/2^m)$ and $\mathcal{I}_m\subset  \mathcal{I}_{m+1}$. 
	For each $m \geq 1$, we define a finite measure $\nu_m$ on $\mathbb{R}$ by 
	$$\nu_m([a,b])=\sum_{z\in  \mathcal{I}_m} \mu(\{x\in \cA: |x-z|\in [a,b]\})~,~\forall \, 0\leq a\leq b<\infty.$$
	Then, $\nu_m$ is supported on $[0,r_0]$ and $\nu_m([0,r_0])=\# \mathcal{I}_m<\infty$.
	By Lemma~\ref{Lem:good-radii}, for each rational number $\lambda_0>0$ the Lebesgue measure of the set
	\[\mathcal{L}_m(\lambda_0)=\left\{r\in[0,r_0]:\sum_{n=0}^{\infty}\nu_m\bigl([r-e^{-n\lambda_0},r+e^{-n\lambda_0}]\bigr)<\infty\right\}\]
	is equal to $r_0$.
	Hence, the Lebesgue measure of the set $\mathcal{L}_m:=\bigcap_{\lambda_0\in \mathbb{Q}^{+}}\mathcal{L}_m(\lambda_0)$ is equal to $r_0$.
	Therefore, we can choose $r_m\in \mathcal{L}_m\cap [r_0/2^{m},r_0/2^{m-1})$.
	Let $\mathcal{Q}_m$ be the partition induced by the balls $\{B(z,r_m)\}_{z\in \mathcal{I}_m}$ covering $\cA$.
	Then,  for each $\lambda_0\in \mathbb{Q}^{+}$, by the choice of $r_m$ we have
	\begin{align*}
		\sum_{n\geq0}\mu\bigl(B(\partial\mathcal{Q}_m,e^{-\lambda_0 n})\cap\cA\bigr)&\leq \sum_{n=0}^{\infty} \sum_{z\in \mathcal{I}_m} \mu(\{x\in \cA:|x-z|\in [r_m-e^{-n\lambda_0},r_m+e^{-n\lambda_0}] \} )\\
		&=\sum_{n=0}^{\infty}\nu_m\bigl([r_m-e^{-n\lambda_0},r_m+e^{-n\lambda_0}]\bigr)<\infty.
	\end{align*}
	We now construct the partitions $\cP_m$ inductively.
	Set $\cP_1:=\mathcal Q_1$ and $\cP_{m+1}:=\cP_m\vee\mathcal Q_{m+1}$ for every $m\geq1$.
	By construction, $\cP_m\leq\cP_{m+1}$, each $\cP_m$ is induced by balls covering $\cA$,  ${\rm diam}(\cP_m)<2^{2-m}r_0$.
	Since the boundary of $\cP_m$ is contained in the union of the  boundary of $\{\mathcal{Q}_k\}_{k=1}^{m}$, for each rational number $\lambda_0>0$, we have 
	\begin{align*}
		\sum_{n\geq0}\mu\bigl(B(\partial\mathcal{P}_m,e^{-\lambda_0 n})\cap\cA\bigr) \leq \sum_{k=1}^{m} \sum_{n\geq0}\mu\bigl(B(\partial\mathcal{Q}_k,e^{-\lambda_0 n})\cap\cA\bigr)<\infty.
	\end{align*}
	This completes the proof of the lemma.
\end{proof}

Fix a probability measure $\mu$ supported on $\cA$.
Let $\{\cP_m\}_{m\geq 1}$ be chosen in Lemma \ref{Lem:partitions}.
For each $m>0$, we set the rational number $\lambda_m=1/m>0$.
Then, by Lemma \ref{Lem:partitions} we have
$$\sum_{n\geq0}\mu\bigl(B(\partial\mathcal{P}_m,e^{-\lambda_m n})\cap\cA\bigr)<\infty.$$ 
Hence, we can choose $n_m\geq m$ such that 
\begin{equation}\label{eq:choice-nm}
	\sum_{n\geq n_m}\mu\bigl(B(\partial\mathcal{P}_m,e^{-\lambda_m n})\cap\cA\bigr)<2^{-m}.
\end{equation}
Define the partition 
$$\cP=\bigvee_{m\geq 1} \bigvee_{n\geq n_m}f^{-n} \cP_m.$$
Then, $\cP$ is a measurable partition of $\cA$ modulo $\mu$.
For every measurable partition $\xi$, we denote $\sigma(\xi)$ the $\sigma$-algebra generated by $\xi$.

\subsection{$W^s$-metrically transitive implies K-property}
In the previous section, we constructed a measurable partition $\cP$.
We now show that the $\sigma$-algebra generated by $\cP$ satisfies the conditions in Definition~\ref{Def:K-property} for a tail $\sigma$-algebra.
This then allows us to show that $W^s$-metric transitivity implies the K-property.
\begin{Lemma}\label{Lem:tail-al}
	Let $\mu$ be an $f$-invariant probability measure supported on $\cA$, and let $\cG$ be the $\sigma$-algebra generated by the partition $\cP$ defined above.
	Then, $f^{-1}\cG \subset \cG$ and $\bigvee_{j\geq 0}f^j \cG=\sB(\cA)$ modulo $\mu$.
\end{Lemma}
\begin{proof}
	By construction, we have
	$f^{-1}\cP=\bigvee_{m\geq1}\bigvee_{n\geq n_m+1}f^{-n}\cP_m\leq\cP$.
	Hence, $f^{-1}\cG\subset\cG$.	
	Since $f$ is invertible on $\cA$, we have
	$$
	\bigvee_{j\geq0}f^j\cG
	\supset f^{n_m}\cG
	\supset\sigma(\cP_m)
	$$
	for every $m\geq1$.
	Since $\operatorname{diam}(\cP_m)\to0$ as $m\to\infty$, it follows that $\vee_{j\geq 0}f^j \cG=\sB(\cA)$ modulo $\mu$.
	This completes the proof of the lemma.
\end{proof}

\begin{proof}[Proof of Theorem \ref{thm:reduction}]
	Assume that $\mu$ satisfies (H1)--(H4) and is $W^s$-metrically transitive.
	Recall the partition $\cP$ and the $\sigma$-algebra $\cG$ defined above.
	By Lemma~\ref{Lem:tail-al}, to prove that $\mu$ has the K-property, it suffices to show that every set
	$$D\in\bigcap_{j\geq0}f^{-j}\cG$$
	satisfies $\mu(D)\in\{0,1\}$.
	We shall prove that every such set $D$ is $s$-saturated.
	The desired conclusion then follows from the $W^s$-metric transitivity of $\mu$.
	Note that for every $x\in D$, if $y\in(f^{-j}\cP)(x)$ for some $j\geq0$, then $y\in D$. 
	
	On the one hand, by inequality \eqref{eq:choice-nm} and the $f$-invariance of $\mu$, we have
	\begin{align*}
		&\sum_{m=1}^{\infty} \mu \Big(\bigcup_{n\geq n_m} \{x\in \cA:f^n(x)\in B(\partial\mathcal{P}_m,e^{-\lambda_m n})\} \Big) \\
		\leq &\sum_{m=1}^{\infty} \sum_{n=n_m}^{\infty} \mu(\{x\in \cA:f^n(x)\in B(\partial\mathcal{P}_m,e^{-\lambda_m n})\})<\infty.
	\end{align*}
	By the Borel--Cantelli lemma, there exists a set $\Gamma_D\subset\cA$ of full $\mu$-measure such that, for every $x\in\Gamma_D$, there exists $m_x\geq1$ satisfying
	$$
	f^n(x)\notin B(\partial\cP_m,e^{-\lambda_m n})
	$$
	for all $m\geq m_x$ and $n\geq n_m$.
	
	On the other hand, for each $m\geq 1$, by Lemma \ref{Lem:partitions}, for each rational number $q>0$, we also have
	$$\sum_{n=n_m}^{\infty} \mu(\{x\in \cA:f^n(x)\in B(\partial\mathcal{P}_m,e^{-q n})\})<\infty.$$
	Applying the Borel-Cantelli lemma again and taking a countable intersection of full $\mu$-measure sets, we may shrink $\Gamma_D$ if necessary, so that
	for every $x\in\Gamma_D$, every $m\geq1$, and every rational number $q>0$, there exists
	an integer $k_{q,m}(x)\geq n_m$ such that $f^n(x)\notin B(\partial\cP_m,e^{-qn})$ for every $n\geq k_{q,m}(x)$.
	
	Recall that $\mu(\Gamma)=1$. 
	Replacing $\Gamma_D$ by $\Gamma_D\cap\Gamma$ if necessary, we may assume that $\Gamma_D\subset\Gamma$, while still having $\mu(\Gamma_D)=1$.
	We claim that $W^s(x)\cap \Gamma_D \subset D$ for every $x\in\Gamma_D\cap D$.
	Fix $y\in W^s(x)\cap\Gamma_D$.
	Then there exist constants $\alpha(x,y)>0$ and $C(x,y)>0$ such that
	$$|f^n(x)-f^n(y)|\leq C(x,y)\cdot e^{-n\alpha(x,y)},~~\forall n\geq 1.$$
	Recall that $\lambda_m\leq1/m$ and $n_m\geq m$.
	Hence, there exists an integer $M(x,y)>m_x$ such that, for every $m\geq M(x,y)$, 
	$$|f^n(x)-f^n(y)|\leq C(x,y)\cdot e^{-n\alpha(x,y)}< e^{-n\lambda_m},~~\forall n\geq n_m.$$
	Since $x\in\Gamma_D$, we also have $f^n(x)\notin B(\partial\mathcal{P}_m,e^{-\lambda_m n})$ for all $m\geq M(x,y)$ and $n\geq n_m$.
	Consequently, $f^n(y)\in\cP_m(f^n(x))$ for all $m\geq M(x,y)$ and $n\geq n_m$.
	
	Choose a rational number $\alpha_0\in(0,\alpha(x,y)/2)$.
	For each $1\leq m<M(x,y)$, by the construction of $\Gamma_D$ and the exponential convergence of the orbits of $x$ and $y$, there exists an integer $k_m\geq1$ such that
	$$|f^n(x)-f^n(y)|< e^{-n\alpha_0},~~f^n(x)\notin B(\partial\mathcal{P}_m,e^{-\alpha_0 n}),~~\forall n\geq k_m.$$
	Consequently, $f^n(y)\in\cP_m(f^n(x))$ for all $n\geq k_m$ and $1\leq m<M(x,y)$.
	Choose an integer $j=j(x,y)\geq0$ sufficiently large that $n_m+j\geq k_m$ for every $1\leq m<M(x,y)$.
	Combining this with the preceding argument, we obtain $f^n(y)\in\cP_m(f^n(x))$ for every $m\geq1$ and every $n\geq n_m+j$.
	It follows that
	$$
	y\in\Bigl(\bigvee_{m\geq1}\bigvee_{n\geq n_m+j}f^{-n}\cP_m\Bigr)(x)
	=(f^{-j}\cP)(x).
	$$
	By the choice of $D$, we conclude that $y\in D$.
\end{proof}

\subsection{Proof of Theorem~\ref{Thm:metrically-transitive}: $W^s$-metric transitivity}\label{SEC:Exceptional-set}
In this section, we assume that $\mu$ is a weakly mixing SRB measure satisfying {\rm (H1)--(H4)} and prove that $\mu$ is $W^s$-metrically transitive.
Recall that at the end of Section~\ref{SEC:Prelim}, we assumed that $W^u(z)\subset\cA$ for every point $z$ in the regular set $\Gamma$ of $\mu$.
For a Borel set $E$, we denote its characteristic function by $\BBone_E$.
The following proposition can be found in \cite{Anosov}; see also \cite{LuoYang} for a proof.
\begin{Proposition}\label{Pro:exceptional-set}
Let $A \subset \cA$ be a measurable set with $\mu(A) > 0$.
For any $\varepsilon \in (0,1)$, there exists $n_0 \in \NN$ such that for every $n \ge n_0$, there is a measurable set $M_\varepsilon^n \subset \cA$ with $\mu(M_\varepsilon^n) < \varepsilon$ satisfying: for every $z \in \Gamma$ and any $w, w' \in W_{\loc}^u(z) \setminus M_\varepsilon^n$,
\[
	\BBone_{f^n(A)}(w) = \BBone_{f^n(A)}(w').
\]
\end{Proposition}

\begin{proof}
Choose a continuous function $\varphi:\cA\to\R$ such that $h:=\BBone_A-\varphi$ satisfies $\int_{\cA}h^2\,\ud\mu<\varepsilon^3/16$.
Set $M_\varepsilon^0:=\{x\in\cA:|h(x)|>1/4\}$.
Then, we have 
$$\mu(M_\varepsilon^0)=\int_{M_\varepsilon^0} 1\,\ud\mu \leq \int_{M_\varepsilon^0} 16h^2(x)\,\ud\mu\leq \varepsilon^3<\varepsilon.$$
By Theorem~\ref{Thm:local-manifolds}{\rm (3)} and Lemma~\ref{Lem:Lyapunov-norm}{\rm (1)}, for every $z\in\Gamma$, every $w,w'\in W_{\loc}^u(z)$, and every $n\geq0$, we have
$$
|f^{-n}(w)-f^{-n}(w')|
\leq 2\|f^{-n}(w)-f^{-n}(w')\|'_{f^{-n}z}
\leq 4\delta_1 e^{-n\chi/2}.
$$
By the uniform continuity of $\varphi$ on the compact set $\cA$, there exists $n_0\in\NN$ such that $|\varphi(x)-\varphi(y)|<1/4$ whenever $x,y\in\cA$ and $|x-y|\leq 4\delta_1 e^{-n_0\chi/2}$.
For each $n\geq n_0$, set $M_\varepsilon^n:=f^n(M_\varepsilon^0)$.
By the $f$-invariance of $\mu$, we have $\mu(M_\varepsilon^n)=\mu(M_\varepsilon^0)<\varepsilon$.
Then, for any $n\geq n_0$ and any $w,w'\in W_{\loc}^u(z)\setminus M_\varepsilon^n$, we have
\begin{align*}
	\bigl|\BBone_{f^n(A)}(w) - \BBone_{f^n(A)}(w')\bigr|
	&= \bigl|\BBone_A(f^{-n}w) - \BBone_A(f^{-n}w')\bigr| \\
	&\le |\varphi(f^{-n}w) - \varphi(f^{-n}w')| + |h(f^{-n}w)| + |h(f^{-n}w')| < \frac{1}{4} + \frac{1}{4} + \frac{1}{4} < 1,
\end{align*}
which implies $\BBone_{f^n(A)}(w) = \BBone_{f^n(A)}(w')$.
\end{proof}

\begin{proof}[Proof of Theorem~\ref{Thm:metrically-transitive}]
Suppose, for a contradiction, that there exists an $s$-saturated set $A\subset\cA$ with $0<\mu(A)<1$.
We can then choose $\ell\geq1$ and a compact set $K\subset\Lambda_\ell$ such that
$$
\mu(K)>\mu(A).
$$
Fix sufficiently small parameters $\delta$ and $r_1=r_1(\ell,\delta)$ as in Section~\ref{SEC:Holonomy-SRB} and Theorem~\ref{Thm:SRB}, and choose $\alpha\in(0,r_1/4)$.
By Proposition~\ref{Pro:rectangle-covering}, there are finitely many pairwise disjoint $\alpha$-rectangles $\{\Pi_1,\dots,\Pi_{N_*}\}$ covering $K$ modulo $\mu$, with $\mu(\Pi_i)>0$ for every $1\leq i\leq N_*$.
Each $\Pi_i$ is contained in the intersection of its parent stacks $S_i^u$ and $S_i^s$, with corresponding leaf partitions $\xi_i^u$ and $\xi_i^s$, respectively, and satisfies the following two properties:

\smallskip
\noindent {\textit{Conditional measures.}}
Denote by $\nu_{i,x}$ the normalized induced volume on $\xi_i^u(x)$.
Since $\mu$ is an SRB measure, applying Theorem~\ref{Thm:SRB} with parameter $1/2$ and fixing $\delta\leq\delta_0(1/2,\ell)$ independently of the arbitrary $\varepsilon$ chosen below, we obtain a constant $C_0:=\max\{2,(41/39)^{d_u}\}$ such that, for every $1\leq i\leq N_*$,
\begin{equation}\label{eq:K-SRB-bound} 
	C_0^{-1}\leq\frac{\ud\mu_{\xi_i^u(x)}}{\ud\nu_{i,x}}(y)\leq C_0
	\quad \forall\,y\in\xi_i^u(x),
	\qquad
	\frac{\nu_{\xi_i^u(x)}(\xi_i^u(x))}{\nu_{\xi_i^u(z)}(\xi_i^u(z))}
	\leq C_0
	\quad \forall\,x,z\in S_i^u,
\end{equation}
where the first inequality holds for $\mu$-almost every $x\in S_i^u$.

\smallskip

\noindent {\textit{Stable holonomy.}}
There exists a constant $C_H>1$ such that, for every $1\leq i\leq N_*$ and any $x,z\in\Pi_i$, the stable holonomy
$h^s_{x,z}:\Pi_i\cap\xi_i^u(x)\to\Pi_i\cap\xi_i^u(z)$
is well defined and satisfies 
$$C_H^{-1}\leq\Jac(h^s_{x,z})(v)\leq C_H,~~~~\forall v\in \Pi_i\cap\xi_i^u(x).$$
Indeed, since $\mu(\Pi_i)>0$, there exists a point $x_i\in\Pi_i$ such that $\mu_{\xi_i^u(x_i)}(\Pi_i\cap\xi_i^u(x_i))>0$.
By inequality \eqref{eq:K-SRB-bound}, we have $\nu_{\xi_i^u(x_i)}(\Pi_i\cap\xi_i^u(x_i))>0$.
Since $\Pi_i$ is a rectangle, Theorem~\ref{Thm:holonomy} applied to $h^s_{x_i,x}$ yields $\nu_{\xi_i^u(x)}(\Pi_i\cap\xi_i^u(x))>0$ for every $x\in\Pi_i$.
The conclusion then follows directly from Theorem~\ref{Thm:holonomy}.

\medskip

Since $\mu$ is weakly mixing, there exist $\alpha_0 > 0$ and a sequence $n_k \to \infty$ such that
\begin{equation}\label{eq:wm-sequence}
	\mu\bigl(f^{n_k}A \cap \Pi_i\bigr) > \alpha_0
	\quad \text{for all } k \ge 1 \text{ and } 1 \le i \le N_*.
\end{equation}
We claim that for every $1\leq i\leq N_*$,
\begin{equation}\label{eq:main-K-claim}
	\lim_{k\to\infty}\mu\bigl(\Pi_i\setminus f^{n_k}A\bigr)=0.
\end{equation}
Assuming \eqref{eq:main-K-claim}, since $\{\Pi_1,\dots,\Pi_{N_*}\}$ covers $K$ modulo $\mu$, we obtain
$$
\mu\bigl(K\setminus f^{n_k}A\bigr)
\leq\sum_{i=1}^{N_*}\mu\bigl(\Pi_i\setminus f^{n_k}A\bigr)
\longrightarrow0
\qquad\text{as }k\to\infty.
$$
By the $f$-invariance of $\mu$, letting $k\to\infty$ in the inequality
$\mu(K)\leq\mu(f^{n_k}A)+\mu(K\setminus f^{n_k}A)$ yields $\mu(K)\leq\mu(A)$, a contradiction.

It remains to prove \eqref{eq:main-K-claim}.
Fix $1\leq i\leq N_*$ and $\varepsilon\in(0,1)$, and set 
$$\varepsilon':=\min\Big\{\frac{\alpha_0}{2},~\frac{1}{2}C_0^{-1}\varepsilon\alpha_0\Big\}.$$
Recall that each plaque $\xi_i^u(x)$, with $x\in\Pi_i$, is contained in $W_{\loc}^u(x_0)$ for some $x_0\in K \subset \Lambda_{\ell}$.
By Proposition~\ref{Pro:exceptional-set}, we can choose $k_0$ such that, 
\begin{itemize}
 \item	for every $k\geq k_0$, there exists a measurable set $M_k:=M_{\varepsilon'}^{n_k}\subset\cA$ with $\mu(M_k)<\varepsilon'$ for which $\BBone_{f^{n_k}A}$ is constant on $(\Pi_i\cap\xi_i^u(x))\setminus M_k$, for every $x\in\Pi_i$.
\end{itemize}
In particular, for every $x\in(\Pi_i\cap f^{n_k}A)\setminus M_k$, we have $(\Pi_i\cap\xi_i^u(x))\setminus M_k \subset f^{n_k} A$ and so
\begin{equation}\label{eq:diff-in-M}
	(\Pi_i\cap\xi_i^u(x))\setminus f^{n_k}A
	\subset\Pi_i\cap\xi_i^u(x)\cap M_k.
\end{equation}
\begin{Claim}
	For every $k\geq k_0$, we have
	$$
	\mu\left(\big\{x\in(\Pi_i\cap f^{n_k}A)\setminus M_k:
	\nu_{i,x}\bigl(\Pi_i\setminus f^{n_k}A\bigr)<\varepsilon\big\}\right)>0.
	$$
\end{Claim}

\begin{proof}[Proof of the Claim]
	By inequality \eqref{eq:wm-sequence} and the choice $\mu(M_k)<\varepsilon'\leq\alpha_0/2$, we have
	$$
	\mu\bigl((\Pi_i\cap f^{n_k}A)\setminus M_k\bigr)>\alpha_0/2.
	$$
	Suppose that the claim fails.
	Then, by \eqref{eq:diff-in-M}, we have
	$\nu_{i,x}(\Pi_i\cap M_k)\geq\nu_{i,x}(\Pi_i\setminus f^{n_k}A)\geq\varepsilon$
	for $\mu$-almost every $x\in(\Pi_i\cap f^{n_k}A)\setminus M_k$.
	Combining this with \eqref{eq:K-SRB-bound}, we obtain
	$\mu_{\xi_i^u(x)}(\Pi_i\cap M_k)\geq C_0^{-1}\nu_{i,x}(\Pi_i\setminus f^{n_k}A)$.
	Consequently, by the disintegration of $\mu$ along $\xi_i^u$, we have
	\begin{align*}
		\mu(M_k)\geq\mu(S_i^u\cap M_k)
		&\geq\int_{(\Pi_i\cap f^{n_k}A)\setminus M_k}
		\mu_{\xi_i^u(x)}(\Pi_i\cap M_k)\,\ud\mu(x)\\
		&\geq C_0^{-1}\varepsilon\,
		\mu\bigl((\Pi_i\cap f^{n_k}A)\setminus M_k\bigr)\\
		&>\frac{1}{2}C_0^{-1}\varepsilon\alpha_0
		\geq\varepsilon',
	\end{align*}
	contradicting $\mu(M_k)<\varepsilon'$.
\end{proof}
We are now ready to complete the proof of the theorem.
By the disintegration of $\mu$ along $\xi_i^u$ and inequality \eqref{eq:K-SRB-bound}, we have
$$
\mu\bigl(\Pi_i\setminus f^{n_k}A\bigr)
=\int_{S_i^u}\mu_{\xi_i^u(z)}\bigl(\Pi_i\setminus f^{n_k}A\bigr)\,\ud\mu(z)
\leq C_0\int_{S_i^u}\nu_{i,z}\bigl(\Pi_i\setminus f^{n_k}A\bigr)\,\ud\mu(z).
$$
Thus, it suffices to show that, for all sufficiently large $k$, we have $\nu_{i,z}(\Pi_i\setminus f^{n_k}A)<C_0C_H\varepsilon$ for $\mu$-almost every $z\in S_i^u$.

Since $A$ is $s$-saturated, there exists a subset $\Gamma_A\subset\Gamma$ with $\mu(\Gamma_A)=1$ such that $W^s(x)\cap\Gamma_A\subset A$ for every $x\in A\cap\Gamma_A$.
In particular, for every $k\geq1$ and all $y,y'\in f^{n_k}(\Gamma_A)$ with $y'\in W^s(y)$, we have $y\in f^{n_k}A$ if and only if $y'\in f^{n_k}A$.
Since $\mu(f^{n_k}(\Gamma_A))=1$ for every $k\geq1$, for $\mu$-almost every $z\in S_i^u$, we have~\eqref{eq:K-SRB-bound} and
$$
\nu_{\xi_i^u(z)}\bigl(\xi_i^u(z)\setminus f^{n_k}(\Gamma_A)\bigr)=0.
$$
Fix an integer $k\geq k_0$. By the Claim, there is a point $x\in(\Pi_i\cap f^{n_k}A)\setminus M_k$ such that
\begin{enumerate}
	\item[(i)] $\nu_{i,x}\bigl(\Pi_i\setminus f^{n_k}A\bigr)<\varepsilon$;
	\item[(ii)] $\nu_{\xi_i^u(x)}\bigl(\xi_i^u(x)\setminus f^{n_k}(\Gamma_A)\bigr)=0$.
\end{enumerate}
Note that $\nu_{i,z}(\Pi_i\setminus f^{n_k}A)<C_0C_H\varepsilon$ holds trivially when $\Pi_i\cap\xi_i^u(z)=\varnothing$.
Fix such a $z$ with $\Pi_i\cap\xi_i^u(z)\neq \varnothing$ and $\nu_{\xi_i^u(z)}(\xi_i^u(z)\setminus f^{n_k}(\Gamma_A))=0$.
Let $h^s_{x,z}:\Pi_i \cap \xi_i^{u}(x) \to \Pi_i \cap \xi_i^u(z)$ be the holonomy map.
Since every $y\in\Pi_i\cap\xi_i^u(x)$ and $h^s_{x,z}(y)$ lie on the same local stable plaque, the $s$-saturation property gives
$$
\bigl(\Pi_i\cap\xi_i^u(z)\cap f^{n_k}(\Gamma_A)\bigr)\setminus f^{n_k}A
\subset h^s_{x,z}\Bigl(\bigl((\Pi_i\cap\xi_i^u(x))\setminus f^{n_k}A\bigr)\cup\bigl(\xi_i^u(x)\setminus f^{n_k}(\Gamma_A)\bigr)\Bigr).
$$
Since both $\xi_i^u(x)\setminus f^{n_k}(\Gamma_A)$ and $\xi_i^u(z)\setminus f^{n_k}(\Gamma_A)$ have zero induced volume, Theorem~\ref{Thm:holonomy} and \eqref{eq:K-SRB-bound} yield
\begin{align*}
	\nu_{i,z}\bigl(\Pi_i\setminus f^{n_k}A\bigr)
	&\leq \frac{\nu_{\xi_i^u(z)}\bigl((\Pi_i\cap\xi_i^u(z))\setminus f^{n_k}A\bigr)}{\nu_{\xi_i^u(z)}(\xi_i^u(z))} \\
	&\leq \frac{\nu_{\xi_i^u(z)}\Bigl(h^s_{x,z}\bigl((\Pi_i\cap\xi_i^u(x))\setminus f^{n_k}A\bigr)\Bigr)}{\nu_{\xi_i^u(z)}(\xi_i^u(z))} \\
	&\leq\frac{C_H\,\nu_{\xi_i^u(x)}\bigl((\Pi_i\cap\xi_i^u(x))\setminus f^{n_k}A\bigr)}{\nu_{\xi_i^u(z)}(\xi_i^u(z))} \\
	&\leq\frac{C_H\,\nu_{\xi_i^u(x)}\bigl((\Pi_i\cap\xi_i^u(x))\setminus f^{n_k}A\bigr)}{C_0^{-1}\nu_{\xi_i^u(x)}(\xi_i^u(x))}\\
	&=C_0C_H\,\nu_{i,x}\bigl(\Pi_i\setminus f^{n_k}A\bigr) 
	<C_0C_H\varepsilon.
\end{align*}
Therefore, for each $k\geq k_0$ we have $\mu(\Pi_i\setminus f^{n_k}A)\leq C_0^2C_H\varepsilon$.
Since $\varepsilon>0$ is arbitrary, this proves~\eqref{eq:main-K-claim} and completes the proof of Theorem~\ref{Thm:metrically-transitive}.
\end{proof}

\section{Proof of Theorem~\ref{Thm:K-to-B}: the B-property}\label{SEC:B-property}
Recall that $f:\cA\to\cA$ is invertible, and hence $(\cA,\sB(\cA),\mu,f^{-1})$ is an invertible ergodic measure-preserving system.
Moreover, as an ergodic SRB measure, $\mu$ is non-atomic.

In this section, we prove Theorem~\ref{Thm:K-to-B} by showing that the sequence of partitions $\{\cP_m\}_{m\geq1}$ constructed in Lemma~\ref{Lem:partitions} satisfies the very weak Bernoulli property for the measure-preserving system $(\cA,\sB(\cA),\mu,f^{-1})$.
Then, by Ornstein's theorem~\cite{Orn70,Orn70b,OrW73}, $(\cA,\sB(\cA),\mu,f^{-1})$ is Bernoulli, and equivalently, $(\cA,\sB(\cA),\mu,f)$ is Bernoulli.

\subsection{The $\bar d$-distance and very weak Bernoulli partitions}\label{SEC:VWB}

Let $(X,\sB_X,\mu)$ be a non-atomic Lebesgue (standard) probability spaces.
For a measurable set $P\subset X$ with $\mu(P)>0$, denote by $\mu_P(\cdot):=\mu(P\cap\cdot)/\mu(P)$ the normalized restriction of $\mu$ to $(P,\sB_P)$, where $\sB_P:=\{B\cap P:B\in\sB_X\}$.
Given a finite \textit{ordered} partition $\cP=\{P_1,\dots,P_N\}$ of $X$, we write $\cP|P:=\{P_1\cap P,\dots,P_N\cap P\}$ for its restriction to $P$, and set $\cP_x:=j$ whenever $x\in P_j$.

Let $T:X\to X$ be an invertible measurable map with measurable inverse.
If $\cP=\{P_1,\cdots,P_N\}$ is an ordered partition of $X$, then for each $i\in\ZZ$, $T^{-i}\cP:=\{T^{-i}P_1,\cdots,T^{-i}P_N\}$ is also an ordered partition of $X$.
Moreover, for any measurable set $E\subset X$, the restriction $\cP|E:=\{P_1\cap E,\cdots,P_N\cap E\}$ is an ordered partition of $E$.

Given two finite ordered partitions $\cP=\{P_1,\dots,P_N\}$ and $\cQ=\{Q_1,\dots,Q_N\}$ of $(X,\sB_X,\mu)$, we define the distance between $\cP$ and $\cQ$ by
$$
d(\cP,\cQ):=\sum_{j=1}^{N}\mu(P_j\triangle Q_j)=2\int_X\BBone_{[\cP_x\neq\cQ_x]}\,\ud\mu(x).
$$
Let $(X,\sB_X,\mu)$ and $(Y,\sB_Y,\nu)$ be two non-atomic Lebesgue probability spaces.
Two sequences of ordered $N$-element partitions $\{\cP^i\}_{i=1}^{n}$ of $X$ and $\{\cQ^i\}_{i=1}^{n}$ of $Y$ are said to be equivalent, denoted by $\{\cP^i\}_{i=1}^{n}\sim\{\cQ^i\}_{i=1}^{n}$, if
$$
\mu\bigl(P_{j_1}^1\cap\dots\cap P_{j_n}^n\bigr)
=\nu\bigl(Q_{j_1}^1\cap\dots\cap Q_{j_n}^n\bigr)
\qquad\text{for all }(j_1,\dots,j_n)\in\{1,\dots,N\}^n.
$$
Given two sequences of ordered $N$-element partitions $\{\cP^i\}_{i=1}^{n}$ of $X$ and $\{\cQ^i\}_{i=1}^{n}$ of $Y$, we define their \emph{$\bar d$-distance} by
$$
\bar d\bigl(\{\cP^i\}_{i=1}^{n},\{\cQ^i\}_{i=1}^{n}\bigr)
:=\inf\left\{
\frac{1}{n}\sum_{i=1}^{n}d(\widetilde\cP^i,\cQ^i):~~
\begin{aligned}
	&\{\widetilde\cP^i\}_{i=1}^{n}\text{ are ordered partitions}\\
	&\text{of }(Y,\sB_Y,\nu)\text{ with }
	\{\widetilde\cP^i\}_{i=1}^{n}\sim\{\cP^i\}_{i=1}^{n}
\end{aligned}
\right\}.
$$
A measurable bijection $\theta:(X,\sB_X,\mu)\to(Y,\sB_Y,\nu)$ is called \emph{$\varepsilon$-measure preserving} if there exists a measurable set $E\in\sB_X$ with $\mu(E)<\varepsilon$ such that
$$
(1-\varepsilon)\mu(B)\leq\nu(\theta(B))\leq(1+\varepsilon)\mu(B)
$$
for every measurable set $B\subset X\setminus E$.
We recall the following criterion due to Ornstein--Weiss~\cite{OrW73}.

\begin{Lemma}\label{Lem:Ornstein}
	Let $\{\cP^i\}_{i=1}^{n}$ and $\{\cQ^i\}_{i=1}^{n}$ be two sequences of ordered partitions of non-atomic standard probability spaces $(X,\sB_X,\mu)$ and $(Y,\sB_Y,\nu)$, respectively.
	Suppose that $\theta:(X,\sB_X,\mu)\to(Y,\sB_Y,\nu)$ is $\varepsilon$-measure preserving and satisfies
	$$
	\mu\left(\left\{x\in X:
	\frac{1}{n}\sum_{i=1}^{n}\BBone_{[\cP_x^i\neq\cQ_{\theta(x)}^i]}
	\leq\varepsilon\right\}\right)\geq1-\varepsilon.
	$$
	Then $\bar d\bigl(\{\cP^i\}_{i=1}^{n},\{\cQ^i\}_{i=1}^{n}\bigr)\leq16\varepsilon$.
\end{Lemma}
Given a finite measurable partition $\cQ$ and $\varepsilon>0$, we say that a property $(\ast)$ holds for \emph{$\varepsilon$-almost every $P\in\cQ$} if the union of the atoms satisfying $(\ast)$ has measure at least $1-\varepsilon$.

\begin{Definition}\label{Def:VWB}
	Let $(X,\sB_X,\mu,T)$ be an invertible measure-preserving system.
	A finite ordered partition $\cP$ of $X$ is called \emph{very weak Bernoulli (VWB)} if, for every $\varepsilon>0$, there exists $N_0=N_0(\varepsilon)\in\NN$ such that, for all $n\geq1$ and $N'\geq N\geq N_0$,
	$$
	\bar{d}\bigl(\{T^{-i}\cP\}_{i=1}^{n},\{T^{-i}\cP|P\}_{i=1}^{n}\bigr)
	<\varepsilon
	$$
	for $\varepsilon$-almost every $P\in\bigvee_{k=N}^{N'}T^k\cP$,
	where the two sequences of partitions are considered on $(X,\sB_X,\mu)$ and $(P,\sB_P,\mu_P)$, respectively.
\end{Definition}

The following celebrated theorem of Ornstein~\cite{Orn70,Orn70b,OrW73} characterizes the Bernoulli property in terms of very weak Bernoulli partitions.
\begin{Theorem}\label{Thm:Ornstein}
If an invertible measure-preserving system $(X, \sB_X, \mu, T)$ admits an increasing sequence of finite VWB partitions generating $\sB_X$, then $(X, \sB_X, \mu, T)$ is Bernoullian.
\end{Theorem}

The main technical result of this section is the following theorem.

\begin{Theorem}\label{Thm:partition-VWB}
	Suppose that {\rm (H1)--(H4)} hold and that $\mu$ is an SRB measure with the K-property.
	Let $\cP$ be a finite partition of $\cA$ induced by finitely many balls covering $\cA$ and satisfying
	\begin{equation}\label{eq:super-regular}
		\sum_{n=0}^{\infty}\mu\bigl(B(\partial\cP,e^{-n\chi/4})\cap\cA\bigr)<\infty.
	\end{equation}
	Then $\cP$ is a very weak Bernoulli partition for the measure-preserving system $(\cA,\sB(\cA),\mu,f^{-1})$.
\end{Theorem}

\begin{proof}[Proof of Theorem~\ref{Thm:K-to-B} assuming Theorem~\ref{Thm:partition-VWB}]
	Let $\{\cP_m\}_{m\geq1}$ be the increasing sequence of partitions constructed in Lemma~\ref{Lem:partitions}.
	By Theorem~\ref{Thm:partition-VWB}, each $\cP_m$ is a VWB partition for $(\cA,\sB(\cA),\mu,f^{-1})$.
	Since $\diam(\cP_m)\to0$ as $m\to\infty$, the sequence $\{\cP_m\}_{m\geq1}$ generates $\sB(\cA)$.
	It follows from Theorem~\ref{Thm:Ornstein} that $(\cA,\sB(\cA),\mu,f^{-1})$ is Bernoulli, and hence so is $(\cA,\sB(\cA),\mu,f)$.
\end{proof}

\subsection{Proof of Theorem~\ref{Thm:partition-VWB}}\label{SEC:Proof-VWB}

To verify that the partition $\cP$ in Theorem~\ref{Thm:partition-VWB} is very weak Bernoulli for $f^{-1}$, by Definition~\ref{Def:VWB} and Lemma~\ref{Lem:Ornstein}, it suffices to show that for every sufficiently small $\varepsilon>0$, there exists $N_0\in\NN$ such that for all $n\geq1$, all $N'\geq N\geq N_0$, and $3\varepsilon$-almost every $P\in\bigvee_{k=N}^{N'}f^{-k}\cP$, there exists a $13\varepsilon$-measure preserving bijection $\theta:(P,\sB_P,\mu_P)\to(\cA,\sB(\cA),\mu)$ satisfying
\begin{equation}\label{e.precise-formula}
	\mu\left(\left\{x\in\cA:\frac{1}{n}\sum_{j=1}^{n}\BBone_{[(f^j\cP)_x\neq(f^j\cP|P)_{\theta^{-1}(x)}]}\leq\varepsilon\right\}\right)\geq1-\varepsilon.
\end{equation}
In this setting, $\theta:(P,\sB_P,\mu_P)\to(\cA,\sB(\cA),\mu)$ is $13\varepsilon$-measure preserving if there exists a measurable set $E\in\sB_P$ with $\mu_P(E)=\mu(E)/\mu(P)>1-13\varepsilon$ such that for every measurable set $B\subset E$,
\begin{equation}\label{e.13-varpesilon}
	\left|\frac{\mu(\theta(B))}{\mu_P(B)}-1\right|
	=\left|\frac{\mu(\theta(B))\cdot\mu(P)}{\mu(B)}-1\right|\leq13\varepsilon.
\end{equation}
Note that it suffices to define $\theta$ as a measurable bijection from a subset $E\subset P$ with $\mu_P(E)>1-13\varepsilon$ onto a subset of $\cA$ of $\mu$-measure greater than $1-13\varepsilon$.
For sufficiently small $\varepsilon$, its inverse then extends to a $26\varepsilon$-measure preserving bijection $\theta^{-1}:(\cA,\sB(\cA),\mu)\to(P,\sB_P,\mu_P)$.

In the remainder of this section, we construct such a map $\theta$, thereby completing the proof of Theorem~\ref{Thm:partition-VWB}.
Fix a sufficiently small $\varepsilon\in(0,1/30)$.
We first fix the geometric parameters and a finite family of rectangles $\{\Pi_i\}_{i=1}^{N_*}$ as follows:
\begin{enumerate}
	\item[(1)] Choose $\eta\in(0,1)$ sufficiently small that $(1+\eta)^4/(1-\eta)^4\leq1+\varepsilon$ and $(1-\eta)^4/(1+\eta)^4\geq1-\varepsilon$.
	\item[(2)] Choose $\ell\geq1$ and a compact set $K\subset\Lambda_\ell$ with $\mu(K)>1-\varepsilon^2/2$.
	\item[(3)] Choose sufficiently small parameters $\delta\leq\delta_0(\eta,\ell)$ and $r_1=r_1(\ell,\delta)$ as in Section~\ref{SEC:Holonomy-SRB} and Theorem~\ref{Thm:SRB} (applied with parameter $\eta$).
	\item[(4)] By inequality \eqref{eq:super-regular}, we can choose $\delta_*>0$ such that
	\begin{equation}\label{eq:delta-star}
		\mu\bigl(B(\partial\cP,\delta_*)\cap\cA\bigr)<\frac{\varepsilon^2}{2}.
	\end{equation}
	Then choose $\alpha\in(0,r_1/4)$ sufficiently small that $4\ell\alpha<\delta_*$ and the conclusion of Proposition~\ref{Prop:holonomy-small} holds for $(K,\delta,\eta)$.
	\item[(5)] 
	By Proposition~\ref{Pro:rectangle-covering}, we can choose finitely many pairwise disjoint $\alpha$-rectangles $\{\Pi_i\}_{i=1}^{N_*}$ covering $K$ modulo $\mu$, with $\mu(\Pi_i)>0$ for every $1\leq i\leq N_*$.
    Each $\Pi_i$ has parent stacks $S_i^u=S^u(w_i,K_i,\delta)$ and $S_i^s=S^s(w_i,K_i,\delta)$ with leaf partitions $\xi_i^u$ and $\xi_i^s$, where $w_i\in K$ and $K_i\subset K\cap B(w_i,\alpha)$ is compact.
\end{enumerate}
As in the proof of Theorem~\ref{Thm:metrically-transitive}, $\mu(\Pi_i)>0$ implies $\nu_{\xi_i^u(x)}(\Pi_i\cap\xi_i^u(x))>0$ for every $x\in\Pi_i$, and hence Proposition~\ref{Prop:holonomy-small} gives $\Jac(h^s_{x,y})\in(1-\eta,1+\eta)$ for all $x,y\in\Pi_i$.

\subsubsection{Leaf-wise intersections}\label{SEC:Leaf-wise}

Recall the Pesin sets $\Lambda_\ell$ from Section~\ref{SEC:Prelim} and the definition of a rectangle from Definition~\ref{Def:rectangle}.
Given a rectangle $\Pi\subset\cA$ with parent stacks $(S^u,S^s)$ and leaf partitions $(\xi^u,\xi^s)$, a subset $E\subset\cA$ is said to intersect $\Pi$ \emph{$s$-leaf-wise} if for every $x\in E\cap\Pi$, one has
$\xi^s(x)\cap\Pi\subset E$.

\begin{Proposition}\label{Pro:s-leaf-wise}
	Let $\cP$ satisfy the assumptions of Theorem~\ref{Thm:partition-VWB}, and let $\Pi\subset\cA$ be a rectangle.
	Then, for every $\varepsilon'>0$, there exists $N_0\in\NN$ such that for all $N'\geq N\geq N_0$ and $\varepsilon'$-almost every $P\in\bigvee_{k=N}^{N'}f^{-k}\cP$, there exists a measurable subset $E\subset P$ intersecting $\Pi$ $s$-leaf-wise with $\mu_P(E)=\mu(E)/\mu(P)\geq1-\varepsilon'$.
\end{Proposition}

\begin{proof}
	For any $y\in\Pi$, the stable plaque $\xi^s(y)$ is contained in $W_{\loc}^s(y_0)$ for some $y_0\in\Lambda_\ell$.
	By Theorem~\ref{Thm:local-manifolds}{\rm (3)--(4)} and Lemma~\ref{Lem:Lyapunov-norm}{\rm (1)}, for any $z_1,z_2\in\xi^s(y)\cap\Pi$ and every $k\geq0$, we have
	$$
	|f^k(z_1)-f^k(z_2)|
	\leq2\|f^k(z_1)-f^k(z_2)\|'_{f^k(y_0)}
	\leq2e^{-k\chi/2}\|z_1-z_2\|'_{y_0}
	\leq4\delta_1e^{-k\chi/2}.
	$$
	Given $\varepsilon'>0$, using inequality~\eqref{eq:super-regular}, there exists $N_0\in\NN$ such that
	$$
	\sum_{k=N_0}^{\infty}\mu\bigl(B(\partial\cP,e^{-k\chi/4})\cap\cA\bigr)<(\varepsilon')^2
	\quad\text{and}\quad
	4\delta_1e^{-k\chi/2}<e^{-k\chi/4},~~\forall\,k\geq N_0.
	$$
	Define the set
	$$
	F:=\bigcup_{k=N_0}^{\infty}f^{-k}\bigl(B(\partial\cP,e^{-k\chi/4})\cap\cA\bigr).
	$$
	Since $\mu$ is $f$-invariant, it follows that
	$$
	\mu(F)\leq\sum_{k=N_0}^{\infty}\mu\bigl(f^{-k}(B(\partial\cP,e^{-k\chi/4})\cap\cA)\bigr)
	=\sum_{k=N_0}^{\infty}\mu\bigl(B(\partial\cP,e^{-k\chi/4})\cap\cA\bigr)<(\varepsilon')^2.
	$$
	Fix $N'\geq N\geq N_0$.
	Then the union of all atoms $P\in\bigvee_{k=N}^{N'}f^{-k}\cP$ satisfying $\mu(P\cap F)>\varepsilon'\mu(P)$ has the following measure estimate:
	$$
	\mu\left(\bigcup\Bigl\{P\in\bigvee_{k=N}^{N'}f^{-k}\cP:\mu(P\cap F)>\varepsilon'\mu(P)\Bigr\}\right)
	\leq\frac{1}{\varepsilon'}\sum_{P}\mu(P\cap F)\leq\frac{1}{\varepsilon'}\mu(F)<\frac{(\varepsilon')^2}{\varepsilon'}=\varepsilon'.
	$$
	Therefore, $\mu(P\cap F)\leq\varepsilon'\mu(P)$ for $\varepsilon'$-almost every $P\in\bigvee_{k=N}^{N'}f^{-k}\cP$.

    For each atom $P\in\bigvee_{k=N}^{N'}f^{-k}\cP$, write $P=\bigcap_{k=N}^{N'}P_k$, where $P_k\in f^{-k}\cP$.
	Let $E_k\subset P_k$ be the maximal subset that intersects $\Pi$ $s$-leaf-wise. 
	Then, by the continuity of the stable plaques (see Lemma~\ref{Lem:stacks}{\rm (3)}), $E_k$ is measurable and
	$$
	E_k:=(P_k\setminus\Pi)\cup\bigl\{z\in P_k\cap\Pi:\xi^s(z)\cap\Pi\subset P_k\bigr\}.
	$$
	If $z\in P_k\setminus E_k$, then $z\in P_k\cap\Pi$ and there exists $x\in(\xi^s(z)\cap\Pi)\setminus P_k$.
	Since $f^k(z)$ and $f^k(x)$ belong to different atoms of $\cP$, the line segment in $\cB$ joining them intersects $\partial\cP$. Hence,
	$$
	\dist\bigl(f^k(z),\partial\cP\bigr)
	\leq|f^k(z)-f^k(x)|
	\leq4\delta_1e^{-k\chi/2}
	<e^{-k\chi/4},
	$$
	which implies that $z\in f^{-k}(B(\partial\cP,e^{-k\chi/4})\cap\cA)\subset F$.
	Thus, $P_k\setminus E_k\subset F$.	
	Set $E:=\bigcap_{k=N}^{N'}E_k\subset P$.
	By construction, $E$ intersects $\Pi$ $s$-leaf-wise and satisfies $P\setminus E\subset P\cap F$.
	Consequently, for $\varepsilon'$-almost every $P\in\bigvee_{k=N}^{N'}f^{-k}\cP$, we have $\mu(P\setminus E)\leq\mu(P\cap F)\leq\varepsilon'\mu(P)$, or equivalently, $\mu_P(E)=\mu(E)/\mu(P)\geq1-\varepsilon'$.
	This completes the proof of the proposition.
\end{proof}

\subsubsection{Local $\varepsilon$-measure preserving map $\theta_\Pi$}\label{SEC:Local-map}

\begin{Proposition}\label{Pro:local-map}
	Let $\Pi\in\{\Pi_i\}_{i=1}^{N_*}$ be a rectangle with parent stacks $(S^u,S^s)$ and corresponding leaf partitions $(\xi^u,\xi^s)$.
	For every measurable subset $E\subset\Pi$ that intersects $\Pi$ $s$-leaf-wise and satisfies $\mu(E)>0$, there exists a measurable bijection $\theta:(E,\mu_E)\to(\Pi,\mu_\Pi)$ with the following properties:
	\begin{itemize}
		\item $|\Jac(\theta)(y)-1|\leq\varepsilon$ for $\mu_E$-almost every $y\in E$;
		\item $\theta(y)\in\xi^u(y)\cap\Pi$ for every $y\in E$.
	\end{itemize}
\end{Proposition}

\begin{proof}
	Since $\mu(E)>0$ and $E\subset\Pi$, by the disintegration of $\mu|_{S^u}$ and the SRB property of $\mu$, we can fix a point $w\in E$ such that $\nu_{\xi^u(w)}(E\cap\xi^u(w))>0$.
	Let $\nu_{E,w}$ and $\nu_{\Pi,w}$ denote the normalized restrictions of $\nu_{\xi^u(w)}$ to $E\cap\xi^u(w)$ and $\Pi\cap\xi^u(w)$, respectively.
	Since any two non-atomic Lebesgue probability spaces are isomorphic, we can choose a measure-preserving bijection
	$$
	\theta_w:\bigl(E\cap\xi^u(w),\nu_{E,w}\bigr)
	\overset{\text{onto}}{\longrightarrow}
	\bigl(\Pi\cap\xi^u(w),\nu_{\Pi,w}\bigr).
	$$
	Equivalently, for every measurable set $D\subset E\cap\xi^u(w)$, we have
	$$
	\nu_{\xi^u(w)}\bigl(\theta_w(D)\bigr)
	=c_0\,\nu_{\xi^u(w)}(D),
	\qquad
	c_0:=\frac{\nu_{\xi^u(w)}(\Pi\cap\xi^u(w))}
	{\nu_{\xi^u(w)}(E\cap\xi^u(w))}.
	$$
	Recall that for every $y\in\Pi$, the stable holonomy map $h^s_{y,w}:\Pi\cap\xi^u(y)\to\Pi\cap\xi^u(w)$ is a homeomorphism.
	Define $\theta:E\to\Pi$ by
	$$
	\theta(y):=h^s_{w,y}\circ\theta_w\circ h^s_{y,w}(y),
	\qquad y\in E.
	$$
	Since $E$ intersects $\Pi$ $s$-leaf-wise, for every $y\in E$ we have
	$$
	h^s_{y,w}(y)\in\xi^u(w)\cap\xi^s(y)\cap\Pi
	\subset E\cap\xi^u(w).
	$$
	Thus, $\theta$ is well defined and, by construction, is a measurable bijection from $E$ onto $\Pi$ satisfying $\theta(y)\in\xi^u(y)\cap\Pi$.
    
    We now estimate the Jacobian of $\theta$.
    Let $B\subset E$ be a measurable subset.
    By the choice of $\alpha$ and Proposition~\ref{Prop:holonomy-small}, the Jacobians of $h^s_{y,w}$ and $h^s_{w,y}$ lie in $(1-\eta,1+\eta)$ for every $y\in S^u$ with $\Pi\cap\xi^u(y)\neq\varnothing$.
    It follows from the definition of $\theta$ that
    $$
    \frac{1-\eta}{1+\eta}\,c_0\,\nu_{\xi^u(y)}(B\cap\xi^u(y))\leq\nu_{\xi^u(y)}\bigl(\theta(B\cap\xi^u(y))\bigr)\leq\frac{1+\eta}{1-\eta}\,c_0\,\nu_{\xi^u(y)}(B\cap\xi^u(y))
    $$
    for every $y\in S^u$ with $\Pi\cap\xi^u(y)\neq\varnothing$.
	
	By Theorem~\ref{Thm:SRB}{\rm (1)} applied with parameter $\eta$, the density $\ud\mu_{\xi^u(y)}/\ud\nu_y$ lies in $[1-\eta,1+\eta]$ for $\mu$-almost every $y\in S^u$.
	Combining this with the preceding estimate, we obtain
	$$
	\left(\frac{1-\eta}{1+\eta}\right)^2c_0\,\mu_{\xi^u(y)}(B\cap\xi^u(y))
	\leq\mu_{\xi^u(y)}\bigl(\theta(B\cap\xi^u(y))\bigr)
	\leq\left(\frac{1+\eta}{1-\eta}\right)^2c_0\,\mu_{\xi^u(y)}(B\cap\xi^u(y)).
	$$
	Integrating over $S^u$ with respect to $\mu$ yields
	$$
	\left(\frac{1-\eta}{1+\eta}\right)^2c_0\,\mu(B)
	\leq\mu\bigl(\theta(B)\bigr)
	\leq\left(\frac{1+\eta}{1-\eta}\right)^2c_0\,\mu(B).
	$$
	In particular, taking $B=E$ and recalling that $\theta(E)=\Pi$, we have
	$$
	\left(\frac{1-\eta}{1+\eta}\right)^2c_0\,\mu(E)
	\leq\mu(\Pi)
	\leq\left(\frac{1+\eta}{1-\eta}\right)^2c_0\,\mu(E).
	$$
	Combining these two estimates, we obtain
	$$
	\left(\frac{1-\eta}{1+\eta}\right)^4\frac{\mu(B)}{\mu(E)}
	\leq\frac{\mu\bigl(\theta(B)\bigr)}{\mu(\Pi)}
	\leq\left(\frac{1+\eta}{1-\eta}\right)^4\frac{\mu(B)}{\mu(E)},
	$$
	or equivalently,
	$$
	\left(\frac{1-\eta}{1+\eta}\right)^4\mu_E(B)
	\leq\mu_\Pi\bigl(\theta(B)\bigr)
	\leq\left(\frac{1+\eta}{1-\eta}\right)^4\mu_E(B).
	$$
	By the choice of $\eta$, it follows that $(1-\varepsilon)\mu_E(B)\leq\mu_\Pi(\theta(B))\leq(1+\varepsilon)\mu_E(B)$ for every measurable set $B\subset E$.
	Hence, $|\Jac(\theta)(y)-1|\leq\varepsilon$ for $\mu_E$-almost every $y\in E$.
\end{proof}

\subsubsection{Global $\varepsilon$-measure preserving map $\theta:P\to\cA$}\label{SEC:gmpm}

Recall that the pairwise disjoint $\alpha$-rectangles $\{\Pi_i\}_{i=1}^{N_*}$ cover $K$ modulo $\mu$ and that $\mu(K)>1-\varepsilon^2/2$.
Set $\Pi_*:=\cA\setminus\bigcup_{i=1}^{N_*}\Pi_i$, so that $\mu(\Pi_*)<\varepsilon^2/2$.
It follows that, for any $N'\geq N\geq1$,
\begin{equation}\label{e.remaining-set}
	\mu(P\cap\Pi_*)\leq\varepsilon\mu(P)
	\quad\text{for }\varepsilon\text{-almost every }P\in\bigvee_{k=N}^{N'}f^{-k}\cP.
\end{equation}
Since $\mu$ has the K-property, it is K-mixing by \cite[Chapter~10.8]{CFS82}.
Consequently, there exists $N_0\in\NN$ such that, for every $N'\geq N\geq N_0$ and for $\varepsilon$-almost every $P\in\bigvee_{k=N}^{N'}f^{-k}\cP$, we have
\begin{equation}\label{e.K_mixing}
	\bigl|\mu_P(\Pi_j)-\mu(\Pi_j)\bigr|
	=\left|\frac{\mu(P\cap\Pi_j)}{\mu(P)}-\mu(\Pi_j)\right|
	\leq\varepsilon\min_{1\leq i\leq N_*}\mu(\Pi_i)
	\leq\varepsilon\mu(\Pi_j),~~\forall 1\leq j\leq N_*.
\end{equation}
Applying Proposition~\ref{Pro:s-leaf-wise} to each $\Pi_i$ ($1\leq i\leq N_*$) with parameter
$$
\varepsilon':=\frac{\varepsilon}{2N_*}\min_{1\leq j\leq N_*}\mu(\Pi_j)
\leq\frac{\varepsilon}{N_*},
$$
and enlarging $N_0$ if necessary, we obtain the following: for every $N'\geq N\geq N_0$ and $\varepsilon$-almost every $P\in\bigvee_{k=N}^{N'}f^{-k}\cP$, for every $1\leq i\leq N_*$ there exist measurable subsets $E_i\subset P$ intersecting $\Pi_i$ $s$-leaf-wise and satisfying
\begin{equation}\label{e.E-i-P}
	\mu_P(E_i)=\frac{\mu(E_i)}{\mu(P)}
	\geq1-\frac{\varepsilon}{2N_*}\min_{1\leq j\leq N_*}\mu(\Pi_j).
\end{equation}
Consequently, for every $N'\geq N\geq N_0$, $3\varepsilon$-almost every $P\in\bigvee_{k=N}^{N'}f^{-k}\cP$ satisfies \eqref{e.remaining-set}, \eqref{e.K_mixing}, and \eqref{e.E-i-P} simultaneously.
Fix such an atom $P\in\bigvee_{k=N}^{N'}f^{-k}\cP$, and set
$$
E:=\bigcup_{i=1}^{N_*}(E_i\cap\Pi_i)\subset P.
$$
Since the rectangles $\Pi_1,\dots,\Pi_{N_*}$ are pairwise disjoint, $E$ satisfies the following properties:
\begin{itemize}
	\item $E\cap\Pi_i=E_i\cap\Pi_i$ intersects $\Pi_i$ $s$-leaf-wise for every $1\leq i\leq N_*$;
	\item $\mu(E)\geq(1-2\varepsilon)\mu(P)$, since by inequalities \eqref{e.remaining-set} and \eqref{e.E-i-P},
	$$
	\mu(P\setminus E)
	\leq\sum_{i=1}^{N_*}\mu(P\setminus E_i)+\mu(P\cap\Pi_*)
	<2\varepsilon\mu(P);
	$$
	\item for every $1\leq i\leq N_*$, $(P\setminus E)\cap\Pi_i=(P\setminus E_i)\cap\Pi_i\subset P\setminus E_i$, so inequality \eqref{e.E-i-P} yields
	\begin{align*}
		\mu\bigl((P\setminus E)\cap\Pi_i\bigr)
		\leq\mu(P\setminus E_i)
		=\mu(P)\bigl(1-\mu_P(E_i)\bigr)\leq\frac{\varepsilon}{2N_*}\mu(P)\min_{1\leq j\leq N_*}\mu(\Pi_j)
		\leq\frac{\varepsilon}{2}\mu(P)\mu(\Pi_i).
	\end{align*}
\end{itemize}
Therefore, by inequality~\eqref{e.K_mixing} and $\varepsilon<1/30$, for every $1\leq i\leq N_*$ we have
\begin{align}
	\left|\frac{\mu(E\cap\Pi_i)}{\mu(E)}-\mu(\Pi_i)\right|
	&=\left|\frac{\mu(P\cap\Pi_i)-\mu((P\setminus E)\cap\Pi_i)-(\mu(P)-\mu(P\setminus E))\mu(\Pi_i)}{\mu(E)}\right| \nonumber \\
	&\leq\frac{\mu(P)}{\mu(E)}\left(\left|\frac{\mu(P\cap\Pi_i)}{\mu(P)}-\mu(\Pi_i)\right|+\frac{\mu(P\setminus E)\mu(\Pi_i)+\mu((P\setminus E)\cap\Pi_i)}{\mu(P)}\right) \nonumber \\
	&\leq\frac{1}{1-2\varepsilon}\left(\varepsilon+2\varepsilon+\frac{\varepsilon}{2}\right)\mu(\Pi_i)
	\leq6\varepsilon\cdot\mu(\Pi_i). \label{eq:13e2}
\end{align}
In particular, $\mu(E\cap\Pi_i)>0$ for every $1\leq i\leq N_*$.

By Proposition~\ref{Pro:local-map}, for each $1\leq i\leq N_*$, there exists a measurable bijection
$$
\theta_i:(E\cap\Pi_i,\mu_{E\cap\Pi_i})\to(\Pi_i,\mu_{\Pi_i})
$$
satisfying the conclusions of that proposition.
Define $\theta:(P,\sB_P,\mu_P)\to(\cA,\sB(\cA),\mu)$ by setting $\theta(z):=\theta_i(z)$ for every $z\in E\cap\Pi_i$ and extending it arbitrarily to a measurable bijection from $P\setminus E$ onto $\Pi_*=\cA\setminus\bigcup_{i=1}^{N_*}\Pi_i$ modulo null sets.
We now verify that $\theta$ satisfies \eqref{e.13-varpesilon} and \eqref{e.precise-formula}.

\begin{Lemma}\label{Lem:13varepsilon}
	The map $\theta:(P,\sB_P,\mu_P)\to(\cA,\sB(\cA),\mu)$ is $13\varepsilon$-measure preserving.
\end{Lemma}

\begin{proof}
	We already have $\mu_P(E)\geq1-2\varepsilon>1-13\varepsilon$.
	For each measurable set $B\subset E$, write $B_i:=B\cap\Pi_i$.
	For each $1\leq i\leq N_*$ with $\mu(B_i)>0$, by Proposition~\ref{Pro:local-map},
	$$
	\left|\frac{\mu_{\Pi_i}(\theta_i(B_i))}{\mu_{E\cap\Pi_i}(B_i)}-1\right|\leq\varepsilon,
	\quad\text{or equivalently},\quad
	\left|\frac{\mu(\theta_i(B_i))\mu(E\cap\Pi_i)}{\mu(B_i)\mu(\Pi_i)}-1\right|\leq\varepsilon.
	$$
	Combining this with $\theta(B_i)=\theta_i(B_i)$ and inequality~\eqref{eq:13e2}, we obtain
	\begin{align*}
		\left|\frac{\mu(\theta(B_i))\mu(E)}{\mu(B_i)}-1\right|
		&\leq\left|\frac{\mu(\theta(B_i))}{\mu(B_i)}\left(\mu(E)-\frac{\mu(E\cap\Pi_i)}{\mu(\Pi_i)}\right)\right|
		+\left|\frac{\mu(\theta(B_i))\mu(E\cap\Pi_i)}{\mu(B_i)\mu(\Pi_i)}-1\right| \\
		&\leq\frac{\mu(\theta(B_i))\mu(E)}{\mu(B_i)\mu(\Pi_i)}\left|\mu(\Pi_i)-\frac{\mu(E\cap\Pi_i)}{\mu(E)}\right|+\varepsilon \\
		&\leq\frac{\mu(\theta(B_i))\mu(E)}{\mu(B_i)}\cdot6\varepsilon+\varepsilon.
	\end{align*}
	Since $\varepsilon<1/30$, it follows that for every $1\leq i\leq N_*$ (trivially when $\mu(B_i)=0$)
	$$
	(1-10\varepsilon)\mu(B_i)\leq\mu(\theta(B_i))\mu(E)\leq(1+10\varepsilon)\mu(B_i).
	$$
	Since the sets $\{B_i\}_{i=1}^{N_*}$ and $\{\theta(B_i)\}_{i=1}^{N_*}$ are pairwise disjoint, summing over $1\leq i\leq N_*$ gives
	$$
	(1-10\varepsilon)\mu(B)\leq\mu(\theta(B))\mu(E)\leq(1+10\varepsilon)\mu(B).
	$$
	Finally, since $(1-2\varepsilon)\mu(P)\leq\mu(E)\leq\mu(P)$ and $\varepsilon<1/30$, we obtain
	$$
	(1-13\varepsilon)\mu(B)
	\leq(1-10\varepsilon)\mu(B)
	\leq\mu\bigl(\theta(B)\bigr)\mu(P)
	\leq \frac{\mu(\theta(B))\mu(E)}{1-2\varepsilon}
	\leq\frac{1+10\varepsilon}{1-2\varepsilon}\mu(B)
	\leq(1+13\varepsilon)\mu(B),
	$$
	and hence
	$$
	\left|\frac{\mu(\theta(B))\mu(P)}{\mu(B)}-1\right|\leq13\varepsilon.
	$$
	This establishes~\eqref{e.13-varpesilon} and completes the proof of the lemma.
\end{proof}

\begin{Lemma}\label{Lem:d-bar-prepare}
	For every $n\geq1$, the map $\theta:P\to\cA$ satisfies~\eqref{e.precise-formula}.
\end{Lemma}

\begin{proof}
	For every $1\leq i\leq N_*$ and every $x\in\Pi_i$, the construction of $\theta$ gives $\theta^{-1}(x)\in\xi_i^u(x)\cap\Pi_i$.
	Thus, both $x$ and $\theta^{-1}(x)$ lie in $W_{\loc}^u(x_0)$ for some $x_0\in K_i\subset\Lambda_\ell$, with $|x-\theta^{-1}(x)|\leq2\alpha$.
	By Theorem~\ref{Thm:local-manifolds}{\rm (3)}, Lemma~\ref{Lem:Lyapunov-norm}{\rm (1)}, and the choice of $\alpha$, for every $j\geq0$ we have
	$$
	|f^{-j}(x)-f^{-j}(\theta^{-1}(x))|
	\leq2\|f^{-j}(x)-f^{-j}(\theta^{-1}(x))\|'_{f^{-j}x_0}
	\leq2e^{-j\chi/2}\|x-\theta^{-1}(x)\|'_{x_0}
	\leq4\ell\alpha<\delta_*.
	$$
	If $(f^j\cP)_x\neq(f^j\cP|P)_{\theta^{-1}(x)}$, then $f^{-j}(x)$ and $f^{-j}(\theta^{-1}(x))$ belong to different atoms of $\cP$.
	Consequently, $f^{-j}(x)\in B(\partial\cP,\delta_*)\cap\cA$, or equivalently, $x\in f^j(B(\partial\cP,\delta_*)\cap\cA)$.
	By Markov's inequality, the $f$-invariance of $\mu$, and the choice of $\delta_*$ ($\mu(B(\partial\cP,\delta_*)\cap\cA)<\varepsilon^2/2$), we obtain
	\begin{align*}
		&\mu\left(\left\{x\in\cA:\frac{1}{n}\sum_{j=1}^{n}\BBone_{[(f^j\cP)_x\neq(f^j\cP|P)_{\theta^{-1}(x)}]}>\varepsilon\right\}\right) \\
		&\qquad\leq\mu(\Pi_*)+\mu\left(\left\{x\in\bigcup_{i=1}^{N_*}\Pi_i:\sum_{j=1}^{n}\BBone_{f^j(B(\partial\cP,\delta_*)\cap\cA)}(x)>n\varepsilon\right\}\right) \\
		&\qquad\leq\mu(\Pi_*)+\frac{1}{\varepsilon n}\int_{\cA}\sum_{j=1}^{n}\BBone_{f^j(B(\partial\cP,\delta_*)\cap\cA)}(x)\,\ud\mu(x) \\
		&\qquad=\mu(\Pi_*)+\frac{1}{\varepsilon}\mu\bigl(B(\partial\cP,\delta_*)\cap\cA\bigr) \\
		&\qquad<\frac{\varepsilon^2}{2}+\frac{\varepsilon}{2}<\varepsilon.
	\end{align*}
	This establishes \eqref{e.precise-formula} and completes the proof of the lemma.
\end{proof}

\begin{proof}[Proof of Theorem~\ref{Thm:partition-VWB}]
For every sufficiently small $\varepsilon>0$, by Section~\ref{SEC:gmpm}, there exists $N_0=N_0(\varepsilon)\in\NN$ such that, for all $n\geq1$, all $N'\geq N\geq N_0$, and $3\varepsilon$-almost every $P\in\bigvee_{k=N}^{N'}f^{-k}\cP$, there exists a map $\theta:P\to\cA$ satisfying the conclusions of Lemmas~\ref{Lem:13varepsilon} and~\ref{Lem:d-bar-prepare}.
Since $\theta$ is $13\varepsilon$-measure preserving, its inverse $\theta^{-1}:(\cA,\sB(\cA),\mu)\to(P,\sB_P,\mu_P)$ is $26\varepsilon$-measure preserving.
Applying Lemma~\ref{Lem:Ornstein} to the sequences of partitions $\{f^i\cP\}_{i=1}^{n}$ and $\{f^i\cP|P\}_{i=1}^{n}$ on $(\cA,\sB(\cA),\mu)$ and $(P,\sB_P,\mu_P)$, respectively, we obtain
$$
\bar d\bigl(\{f^i\cP\}_{i=1}^{n},\{f^i\cP|P\}_{i=1}^{n}\bigr)
\leq26\cdot16\varepsilon<500\varepsilon.
$$
Since $\varepsilon>0$ is arbitrary, we conclude that $\cP$ is a very weak Bernoulli partition for the measure-preserving system $(\cA,\sB(\cA),\mu,f^{-1})$.
\end{proof}

\phantomsection

\bigskip
\begingroup
\footnotesize
\setlength{\parindent}{0pt}

\textbf{Wenhui Ma}\\
Center for Dynamical Systems and Differential Equations,\\
School of Mathematical Sciences, Soochow University, Suzhou 215006, P.R. China\\
\textit{E-mail:} \texttt{mwh\_suda@163.com}

\bigskip
\textbf{Chiyi Luo}\\
School of Mathematics and Statistics, Jiangxi Normal University, Nanchang 330022, P.R. China\\
\textit{E-mail:} \texttt{luochiyi98@gmail.com}

\bigskip
\textbf{Yun Zhao}\\
Center for Dynamical Systems and Differential Equations,\\
School of Mathematical Sciences, Soochow University, Suzhou 215006, P.R. China\\
\textit{E-mail:} \texttt{zhaoyun@suda.edu.cn}\par
\endgroup
\end{document}